\documentclass[11pt,letterpaper]{article}
\usepackage[T1]{fontenc}
\usepackage[margin=1in]{geometry}
\usepackage{amsmath,amsthm,amssymb,mathtools,booktabs,array}
\usepackage{lmodern}
\usepackage{microtype}
\usepackage[authoryear,round]{natbib}
\usepackage{enumitem}
\usepackage{needspace}

\usepackage[colorlinks=true,allcolors=black,linkcolor=blue,citecolor=blue]{hyperref}
\hypersetup{
  pdftitle={Berry-Esseen Bounds for Degenerate U-statistics},
  pdfauthor={Chao Liu, Song-Hao Liu, Qi-Man Shao, Hao Shi, Jing-Yu Xu},
  pdfsubject={Berry-Esseen bounds for degenerate U-statistics},
  pdfkeywords={degenerate U-statistic, spectral rank, Kolmogorov distance, weighted chi-square approximation}
}
\numberwithin{equation}{section}
\theoremstyle{plain}
\newtheorem{theorem}{Theorem}[section]
\newtheorem{proposition}[theorem]{Proposition}
\newtheorem{lemma}[theorem]{Lemma}

\theoremstyle{definition}

\newcommand{\E}{\mathbb E}
\renewcommand{\P}{\mathbb P}
\newcommand{\dK}{d_{\mathrm K}}
\newcommand{\R}{\mathbb R}
\newcommand{\N}{\mathbb N}
\DeclareMathOperator{\Cov}{Cov}
\DeclareMathOperator{\Var}{Var}
\DeclareMathOperator{\tr}{tr}
\DeclareMathOperator{\diag}{diag}

\allowdisplaybreaks[1]

\title{\texorpdfstring{Berry--Esseen Bounds for Degenerate U-statistics}{Berry-Esseen Bounds for Degenerate U-statistics}}
\author{Chao Liu$^{1}$ \quad Song-Hao Liu$^{2}$ \quad Qi-Man Shao$^{3}$\\[0.3em]
Hao Shi$^{4}$ \quad Jing-Yu Xu$^{4}$}
\date{}
\begin{document}
\maketitle
\vspace{-1.5em}
\begin{center}
\small
\begin{minipage}{0.98\textwidth}
\centering
$^{1}$College of Economics, Shenzhen University, Shenzhen 518060, China\\[0.4em]
$^{2}$School of Mathematical Sciences, Dalian University of Technology,\\
Dalian, Liaoning, China\\[0.4em]
$^{3}$Department of Statistics and Data Science,\\
Shenzhen International Center for Mathematics,\\
Southern University of Science and Technology,\\
Shenzhen, Guangdong, 518055, China\\[0.4em]
$^{4}$Department of Statistics and Data Science,\\
Southern University of Science and Technology,\\
Shenzhen, Guangdong, 518055, China\\[0.7em]
\href{mailto:liuc36@szu.edu.cn}{\texttt{liuc36@szu.edu.cn}};\quad
\href{mailto:liusonghao@dlut.edu.cn}{\texttt{liusonghao@dlut.edu.cn}}\\
\href{mailto:shaoqm@sustech.edu.cn}{\texttt{shaoqm@sustech.edu.cn}};\quad
\href{mailto:Hao.Shi@link.cuhk.edu.hk}{\texttt{Hao.Shi@link.cuhk.edu.hk}}\\
\href{mailto:12131253@mail.sustech.edu.cn}{\texttt{12131253@mail.sustech.edu.cn}}
\end{minipage}
\end{center}

\begin{abstract}
Let $U_{n,m}(H)$ be a degenerate U-statistic of Hoeffding rank two based on
i.i.d.\ observations $X_1,\ldots,X_n$ and a fixed symmetric kernel $H$ of
order $m\ge2$ with a finite third absolute moment.
It is known that the limiting distribution of
$n\{U_{n,m}(H)-\E H(X_1,\ldots,X_m)\}$ is a weighted sum of independent
centered $\chi_1^2$ variables, with $r\in\{1,2,\ldots,\infty\}$ nonzero
weights counted with multiplicity.
In this paper, we show that the Berry--Esseen bound in Kolmogorov distance is
$O(n^{-\min\{r,3\}/6})$. Examples are given to show that the bound is optimal.
\end{abstract}

\medskip

\section{Introduction}\label{sec:introduction}

Degenerate U-statistics arise in hypothesis testing, notably in the kernel two-sample test \citep[Theorem~12]{GrettonEtAl2012} and the sample sign covariance test of independence \citep{BergsmaDassios2014}.
Under the null hypothesis, the normalized test statistic converges in distribution to a weighted sum of independent centered $\chi_1^2$ variables.
When the $(1-\alpha)$-quantile of this continuous limit law is used as the critical value, the Kolmogorov distance between the finite-sample and limiting null distributions bounds the absolute difference between the null rejection probability and $\alpha$.
This motivates a Berry--Esseen bound for degenerate U-statistics.

Let $U_{n,m}(H)$ be a U-statistic with symmetric kernel $H$ of fixed order $m\ge2$, based on i.i.d.\ observations $X_1,\ldots,X_n$ with common law $P$, where both $P$ and $H$ remain fixed across all $n$.
Assume $\E|H(X_1,\ldots,X_m)|^3<\infty$ and write $\theta=\E H(X_1,\ldots,X_m)$.
We consider kernels of Hoeffding rank two, for which the first Hoeffding projection vanishes and the second projection $h_2$ is nonzero.
The normalized statistic $n\{U_{n,m}(H)-\theta\}$ then converges in distribution to a weighted chi-square limit \citep[Section~5.5.2]{Serfling1980}.
We write the limit and the Kolmogorov approximation error as
\[
 W=\sum_{j=1}^r\mu_j(Z_j^2-1),\qquad
 \Delta_n=\dK\bigl(n\{U_{n,m}(H)-\theta\},W\bigr),
\]
where $Z_1,Z_2,\ldots$ are independent standard normal variables, $(\mu_j)_{j=1}^r$ are the nonzero eigenvalues of the integral operator with kernel $\binom m2 h_2$, counted with multiplicity, and their number $r\in\N\cup\{\infty\}$ is the spectral rank.

For second-order degenerate kernels, \citet[Theorem~1.1(i)]{BG1999} obtained $O(n^{-1})$ bounds on $\Delta_n$ under stronger moment conditions and a sufficiently large spectral rank, and \citet[Theorem~1.1]{BW2002} gave bounds in terms of tail and truncated moments under the same spectral condition.
Without such a rank threshold, \citet{Yanushkevichiene2010} obtained an $O(n^{-1/12})$ comparison with a finite-sample Gaussian counterpart under moments of order $18/5$.

Recent Gaussian comparison results also address models that vary with the sample size.
\citet{HuangOrbanz2024} constructed heavy-tailed examples with finite third moments of the data for which the approximation error is $\Theta(n^{-1/12})$, and \citet{HuangAusternOrbanz2025} developed broader Gaussian-universality bounds and lower-bound constructions.
In these lower-bound constructions, the data law varies with $n$, and the Gaussian comparison law may also vary with $n$.
The main aim of this paper is to give a sharp rank-dependent rate for fixed $(P,H)$ under a finite third absolute moment of the kernel.

We prove
\begin{equation}\label{xref:lower3:intro-rates}
 \Delta_n=O\!\left(n^{-\min\{r,3\}/6}\right).
\end{equation}
The exponent increases with spectral rank and reaches $1/2$ at rank three.
The bound covers every fixed order $m\ge2$, arbitrary signs of the weights, and kernels with nonzero higher Hoeffding projections.
Moreover, this rate is sharp: for each spectral rank $r$ and every positive sequence $\rho_n=o(n^{-\min\{r,3\}/6})$, there exist a fixed law $P$ and kernel $H$ for which $\Delta_n$ is not $O(\rho_n)$.
At finite rank, the construction realizes any prescribed list of nonzero eigenvalues, counted with multiplicity.

The paper is organized as follows. Section~\ref{sec:mainresults} states the results.
Sections~\ref{sec:mainproof} and~\ref{lower:membedding} prove the upper and lower bounds, respectively.
Section~\ref{sec:pair-proof} gives the auxiliary estimates for the upper bound, and Section~\ref{sec:sharpness-proof} proves those used in the lower-bound constructions.

\section{Main results}\label{sec:mainresults}\label{sec:model}

\textbf{Notation.} Write $\N=\{1,2,\ldots\}$, and write $\mathcal L(V)$ for the law of a random element $V$. For real random variables $A,B$, let
$\dK(A,B)=\sup_{x\in\R}|\P(A\le x)-\P(B\le x)|$.
For a real random variable $V$ and $1\le p<\infty$, write $\|V\|_p=(\E|V|^p)^{1/p}$.
For functions on $\R^d$, $\|f\|_1=\int_{\R^d}|f(x)|\,dx$ and
$\|f\|_\infty=\sup_{x\in\R^d}\|f(x)\|$, with absolute value for scalars,
the Euclidean norm for vectors and the operator norm for matrices.
Constants may depend on the fixed law, kernel, and order unless stated otherwise.

Let $X_1,\ldots,X_n$ be i.i.d.\ with law $P$ on a measurable
space $\mathcal X$. Let $H:\mathcal X^m\to\R$ be a measurable symmetric
kernel of order $m\ge2$. Write $P^s$ for the $s$-fold product of $P$.
The law $P$, kernel $H$, and order $m$ are fixed.
For $n\ge m$, define
\begin{equation}\label{xref:lower3:ustat-definition}
 U_{n,m}(H)=\binom{n}{m}^{-1}
 \sum_{1\le i_1<\cdots<i_m\le n}H(X_{i_1},\ldots,X_{i_m}).
\end{equation}
For a symmetric kernel $g$ of $s$ arguments, define $U_{n,s}(g)$ by replacing $(m,H)$ with $(s,g)$ in \eqref{xref:lower3:ustat-definition}.

Write $\theta=\E H(X_1,\ldots,X_m)$ and assume
\begin{equation}\label{eq:assumption}
 \E|H(X_1,\ldots,X_m)|^3<\infty.
\end{equation}

For $1\le s\le m$, put
$$
 \psi_s(x_1,\ldots,x_s)
 =\E H(x_1,\ldots,x_s,X_{s+1},\ldots,X_m),
 \qquad \psi_0=\theta.
$$
The Hoeffding projections \citep{Hoeffding1948} are
\begin{equation}\label{eq:projection}
 h_s(x_1,\ldots,x_s)
 =\sum_{B\subseteq\{1,\ldots,s\}}(-1)^{s-|B|}\psi_{|B|}(x_B),
\end{equation}
where $|B|$ is the number of elements in $B$ and $x_B=(x_i)_{i\in B}$
contains the arguments indexed by $B$, in increasing index order.
For $B=\varnothing$, $\psi_{|B|}(x_B)=\psi_0=\theta$.
By conditional Jensen's inequality and \eqref{eq:assumption}, each $\psi_s$ belongs to $L^3(P^s)$ for $1\le s\le m$.
Thus \eqref{eq:projection} gives $h_s\in L^3(P^s)\subseteq L^2(P^s)$.
The projections in \eqref{eq:projection} give the decomposition
\begin{equation}\label{eq:full-hoeffding}
 U_{n,m}(H)-\theta
 =\sum_{s=1}^m\binom{m}{s}U_{n,s}(h_s).
\end{equation}
Each $h_s$ is canonical, meaning that $\E[h_s(X_1,\ldots,X_s)\mid X_1,\ldots,X_{s-1}]=0$ almost surely.
Consequently, the statistics $U_{n,s}(h_s)$ are mutually orthogonal in $L^2$ for $1\le s\le m$.
Throughout, we assume
\begin{equation}\label{eq:ranktwo}
 h_1=0\quad P\text{-a.s.},\qquad \|h_2\|_{L^2(P^2)}>0.
\end{equation}
Thus $H$ has Hoeffding rank two, while its higher projections may be nonzero.

Under \eqref{eq:ranktwo}, the first nonzero term in \eqref{eq:full-hoeffding} is $U_{n,2}(k)$ with $k=\binom{m}{2}h_2$. The integral operator $K$ on $L^2(P)$ associated with $k$ is given by
\begin{equation}\label{eq:kernel-operator}
 (Kf)(x)=\int k(x,y)f(y)\,dP(y).
\end{equation}
Since $k$ is symmetric and belongs to $L^2(P^2)$, $K$ is a self-adjoint Hilbert--Schmidt
operator with square-summable real eigenvalues. List its nonzero eigenvalues
$(\mu_j)_{j=1}^r$ with multiplicity, where $r$ is the spectral rank and
$$
 r=\operatorname{rank}(K)\in\N\cup\{\infty\},\qquad
 |\mu_j|\ge|\mu_{j+1}|>0\quad(1\le j<r).
$$
Let $Z_j$ be independent standard normal variables. Define
\begin{equation}\label{eq:target}
 W=\sum_{j=1}^r\mu_j(Z_j^2-1),\qquad
 \Delta_n=\dK\bigl(n\{U_{n,m}(H)-\theta\},W\bigr).
\end{equation}
The variables $Z_j^2-1$ are independent, with mean zero and variance two.
When $r=\infty$, the series for $W$ converges in $L^2$ because
$\E|\sum_{a<j\le b}\mu_j(Z_j^2-1)|^2=2\sum_{a<j\le b}\mu_j^2\to0$
as $a,b\to\infty$ with $a<b$.
\begin{theorem}[]\label{thm:upper}
Suppose that \eqref{eq:assumption} and \eqref{eq:ranktwo} hold.
Then there is a finite constant $C=C(P,H,m)$ such that, for all $n\ge m$,
\refstepcounter{equation}\label{eq:upper-rate}
$$
 \Delta_n\le C
 \begin{cases}
  n^{-1/6},&r=1,\\
  n^{-1/3},&r=2,\\
  n^{-1/2},&3\le r\le\infty.
 \end{cases}
 \eqno(\theequation)
$$
\end{theorem}

\Needspace{8\baselineskip}
The next theorem shows that the rate in Theorem~\ref{thm:upper}
is sharp for each spectral rank.

\begin{theorem}[]\label{thm:sharpness}
Fix an integer $m\ge2$ and $r\in\N\cup\{\infty\}$.
For every positive sequence $\rho_n=o(n^{-\min\{r,3\}/6})$, there exist
a fixed law $P$ and a fixed measurable symmetric kernel $H$ satisfying
\eqref{eq:assumption} and \eqref{eq:ranktwo}, with
$\operatorname{rank}(K)=r$, such that
$$
 \limsup_{n\to\infty}\frac{\Delta_n}{\rho_n}=\infty.
$$
Moreover, if $r<\infty$, the nonzero eigenvalues of $K$ can be any given
$\mu_1,\ldots,\mu_r\in\R\setminus\{0\}$, with multiplicity.
\end{theorem}

\Needspace{12\baselineskip}
\section{Proof of Theorem~\ref{thm:upper}}\label{sec:main-proofs}\label{sec:mainproof}

\noindent\textbf{Outline of the proof.}
The proof proceeds in three steps:
\begin{enumerate}[label=\textbf{Step \arabic*.},leftmargin=*,itemsep=0.25em,topsep=0.3em]
 \item \emph{Hoeffding decomposition and remainder variance.}
 Using \eqref{eq:full-hoeffding} with $h_1=0$, we split $n\{U_{n,m}(H)-\theta\}=A_n+R_n$ into the second-order leading term $A_n=nU_{n,2}(k)$ and the higher-order remainder $R_n$, and bound $\Delta_n\le\eta_n+\delta_n$, where $\eta_n=\dK(A_n+R_n,A_n)$ and $\delta_n=\dK(A_n,W)$. Orthogonality of the Hoeffding projections gives $\E R_n^2=O(n^{-1})$.
 \item \emph{Higher-order remainder $\eta_n$ (Section~\ref{sec:bound-eta}).}
 Partitioning $\{1,\ldots,n\}$ into $m+1$ blocks decomposes $R_n$ into pieces that each depend only on observations outside one block. Combining a conditional characteristic-function bound for $A_n$ with a Fourier concentration inequality yields $\eta_n=O(n^{-\min\{r,3\}/6})$.
 \item \emph{Second-order term $\delta_n$ (Section~\ref{sec:bound-delta}).}
 For $r=\infty$, the truncated-moment bound of \citet[Theorem~1.1]{BW2002} gives $\delta_n=O(n^{-1/2})$. For $r<\infty$, writing $(n-1)U_{n,2}(k)$ as a quadratic form in a normalized vector sum minus a dependent empirical diagonal, we decouple the diagonal by truncating the bulk, replacing it with a moment-matching Gaussian sample, and applying half-block conditioning; a first-order expansion of the Gaussian quadratic distribution function together with leave-one-out centering then yields $\delta_n=O(n^{-\min\{r,3\}/6})$.
\end{enumerate}

\begin{proof}
Since $h_1=0$ and $k=\binom{m}{2}h_2$, \eqref{eq:full-hoeffding} gives
\begin{equation}\label{eq:hoeffding}
 \begin{gathered}
 n\{U_{n,m}(H)-\theta\}=A_n+R_n,\\
 A_n=nU_{n,2}(k),\qquad
 R_n=n\sum_{s=3}^m\binom{m}{s}U_{n,s}(h_s),
 \end{gathered}
\end{equation}
where the sum defining $R_n$ is empty ($R_n=0$) when $m=2$.

We first bound the projection norms and the variance of $R_n$.
Fix $1\le p\le3$. The constant $\psi_0=\theta$ satisfies $|\theta|\le\|H\|_{L^p(P^m)}$.
For $s\ge1$, conditional Jensen's inequality and \eqref{eq:projection} give
\[
 \begin{aligned}
 \|\psi_s\|_{L^p(P^s)}
 &=\bigl\|\E[H(X_1,\ldots,X_m)\mid X_1,\ldots,X_s]\bigr\|_p
 \le\|H\|_{L^p(P^m)},\\
 \|h_s\|_{L^p(P^s)}
 &\le\sum_{B\subseteq\{1,\ldots,s\}}
       \|\psi_{|B|}(X_B)\|_p\\
 &\le\sum_{j=0}^s\binom{s}{j}\|H\|_{L^p(P^m)}
 =2^s\|H\|_{L^p(P^m)}.
 \end{aligned}
\]
In particular, $\|k\|_{L^3(P^2)}\le 4\binom m2\|H\|_{L^3(P^m)}$.
In \eqref{eq:projection}, taking the conditional expectation given $X_1,\ldots,X_{s-1}$ cancels each subset omitting $s$ against the subset obtained by adding $s$. Thus each projection is canonical:
\begin{equation}\label{eq:canonical}
 \E[h_s(X_1,\ldots,X_s)\mid X_1,\ldots,X_{s-1}]=0
 \quad\text{a.s.}
\end{equation}
By symmetry of $h_s$, its integral with respect to any one argument is zero for $P^{s-1}$-almost every choice of the other arguments.

For $1\le s,t\le m$, let $I,{I^{\prime}}\subseteq\{1,\ldots,n\}$, with
$|I|=s$ and $|{I^{\prime}}|=t$.
If $I\ne {I^{\prime}}$, interchange $(I,s)$ and $({I^{\prime}},t)$ if necessary and take $a\in I\setminus {I^{\prime}}$.
The variable $h_t(X_{I^{\prime}})$ is measurable with respect to $(X_i)_{i\ne a}$. By independence, symmetry and \eqref{eq:canonical},
\begin{equation}\label{xref:upper:canonical-orthogonality}
 \E[h_s(X_I)h_t(X_{I^{\prime}})]
 =\E\bigl\{h_t(X_{I^{\prime}})
       \E[h_s(X_I)\mid(X_i)_{i\ne a}]\bigr\}=0.
\end{equation}

Only identical index sets contribute to the variance by \eqref{xref:upper:canonical-orthogonality}. For order $s$, the $\binom ns$ surviving terms cancel one factor $\binom ns^{-1}$ from the squared normalization. The variance formula of \citet[Section~5.2.1, Lemma~B, p.~184]{Serfling1980} therefore gives
\begin{equation}\label{eq:remainder-variance}
 \begin{aligned}
 \E R_n^2
 &=n^2\sum_{s=3}^m
       \frac{\binom{m}{s}^2}{\binom{n}{s}}\|h_s\|_{L^2(P^s)}^2\\
 &\le \frac{C}{n}\sum_{s=3}^m\|h_s\|_{L^2(P^s)}^2
 \qquad(n\ge m).
 \end{aligned}
\end{equation}
Here $\binom{n}{s}\ge(n/s)^s$ for $n\ge s$, so $\binom{n}{s}^{-1}\le s^s n^{-s}\le m^m n^{-3}$ for all $3\le s\le m$.

By the triangle inequality,
\begin{equation}\label{eq:main-split}
 \Delta_n=\dK(A_n+R_n,W)
 \le\underbrace{\dK(A_n+R_n,A_n)}_{\eta_n}
    +\underbrace{\dK(A_n,W)}_{\delta_n}.
\end{equation}

\subsection{Bounding \texorpdfstring{$\eta_n$}{eta\_n}}\label{sec:bound-eta}

When $\mathbf1_{\{A_n+R_n\le x\}}\ne\mathbf1_{\{A_n\le x\}}$, the point $x$ lies between $A_n$ and $A_n+R_n$, so $|A_n-x|\le |R_n|$. Hence
\begin{equation}\label{eta:indicator-bound}
 \begin{aligned}
 \eta_n
 &=\sup_x\left|\E\left[
       \mathbf1_{\{A_n+R_n\le x\}}-\mathbf1_{\{A_n\le x\}}
                         \right]\right|\\
 &\le\sup_x\P\{|A_n-x|\le |R_n|\}.
 \end{aligned}
\end{equation}
To bound the probability in \eqref{eta:indicator-bound}, we split $R_n$ into terms $R_{n,j}$. Each $R_{n,j}$ is fixed given the observations outside its assigned block.
Suppose that $n\ge4(m+1)$.
For $1\le j\le m+1$, define
\begin{equation}\label{eta:blocks}
 B_j=\left\{
       \left\lfloor\frac{(j-1)n}{m+1}\right\rfloor+1,\ldots,
       \left\lfloor\frac{jn}{m+1}\right\rfloor
       \right\}.
\end{equation}
These blocks are disjoint and cover $\{1,\ldots,n\}$.
Their sizes differ by at most one, and $|B_j|\ge\lfloor n/(m+1)\rfloor\ge4$.
Each index set $I$ in $R_n$ has at most $m$ elements, so
$I\cap B_j=\varnothing$ for at least one $j$. Put
\begin{equation}\label{eta:missing-block}
 \begin{gathered}
 a(I)=\min\{j:I\cap B_j=\varnothing\},\qquad
 \mathcal F_{-j}=\sigma(X_i:i\notin B_j),\\
 R_{n,j}=\sum_{s=3}^m\frac{n\binom ms}{\binom ns}
      \sum_{\substack{I\subseteq\{1,\ldots,n\},\ |I|=s\\a(I)=j}}
             h_s(X_I).
 \end{gathered}
\end{equation}
The definition of $a(I)$ counts each summand once, so
$R_n=\sum_jR_{n,j}$. Each $R_{n,j}$ depends only on
$(X_i)_{i\notin B_j}$ and is fixed conditional on $\mathcal F_{-j}$.
Since
$$
 |R_n|\le(m+1)\max_j|R_{n,j}|,
$$
the union bound over $1\le j\le m+1$ in \eqref{eta:indicator-bound} and conditioning on $\mathcal F_{-j}$ yield
\begin{equation}\label{xref:upper:eta-conditional}
 \eta_n\le\sup_x\sum_{j=1}^{m+1}
 \E\left[\P\{|A_n-x|\le(m+1)|R_{n,j}|
                         \mid\mathcal F_{-j}\}\right].
\end{equation}
Fix $j$ and condition on $\mathcal F_{-j}$. Since $R_{n,j}$ depends only on the observations outside $B_j$, the interval in \eqref{xref:upper:eta-conditional} now has fixed half-width $(m+1)|R_{n,j}|$.
We first bound the conditional probability for an arbitrary half-width $u>0$. Applying the Fourier concentration inequality of \citet[(3.12)]{BG1999} (see also \eqref{eta:fourier-concentration}) to the conditional law of $A_n$ with cutoff $1/u$ gives
\begin{equation}\label{eta:conditional-fourier}
 \sup_x\P\{|A_n-x|\le u\mid\mathcal F_{-j}\}
 \le Cu\int_{-1/u}^{1/u}
       |\E(e^{itA_n}\mid\mathcal F_{-j})|\,dt.
\end{equation}
We therefore need a bound for
$|\E(e^{itA_n}\mid\mathcal F_{-j})|$ that is uniform in
$(X_i)_{i\notin B_j}$. The observations in $B_j$ remain i.i.d.\
with law $P$ under this conditioning. By \eqref{eq:hoeffding}, $A_n=nU_{n,2}(k)$, where $k=\binom{m}{2}h_2$ and $h_2$ is the second Hoeffding projection of $H$.
Grouping the pairs by the number of indices in $B_j$ gives
\begin{equation}\label{eta:conditional-leading}
 A_n=\frac2{n-1}\left\{
       \sum_{\substack{u<v\\u,v\in B_j}}k(X_u,X_v)
       +\sum_{u\in B_j}\sum_{v\notin B_j}k(X_u,X_v)
       +\sum_{\substack{u<v\\u,v\notin B_j}}k(X_u,X_v)
                         \right\}.
\end{equation}
Given $\mathcal F_{-j}$, the first sum in \eqref{eta:conditional-leading} pairs the observations within $B_j$. In the middle sum, each $X_u$, $u\in B_j$, enters through the same fixed function $x\mapsto\sum_{v\notin B_j}k(x,X_v)$. The last sum is fixed and therefore contributes a factor of modulus one to the conditional characteristic function.
Put $\sigma^2=\E k(X_1,X_2)^2>0$. The following bound holds with the same constant $C$ for almost every realization of $(X_i)_{i\notin B_j}$.

\Needspace{8\baselineskip}
\begin{proposition}[]\label{eta:bg-cf}
Let $B_j$ and $\mathcal F_{-j}$ be defined in
\eqref{eta:blocks} and \eqref{eta:missing-block}.
For every integer $1\le \ell\le r$, there is a finite
constant $C$, depending only on $m$, $\ell$, $|\mu_\ell|/\sigma$ and
$\sigma^{-3}\E|k(X_1,X_2)|^3$, such that, for
$n\ge4(m+1)$ and $1\le j\le m+1$, almost surely,
\begin{equation}\label{eta:bg-cf-statement}
 \left|\E(e^{itA_n}\mid\mathcal F_{-j})\right|
 \le\min\left\{1,C\left[
       (\sigma|t|)^{-\ell/2}
       +\left(\frac{\sigma|t|}{n}\right)^{\ell/2}\right]\right\},
 \qquad t\ne0.
\end{equation}
The constant is independent of the observations outside $B_j$.
\end{proposition}
Proposition~\ref{eta:bg-cf} is proved in Section~\ref{sec:bg-cf-proof}
by splitting $B_j$ into two sub-blocks and applying Lemmas~5.3 and~6.1 of \citet{BG1999}.
Fix an integer $1\le\ell\le r$ and substitute \eqref{eta:bg-cf-statement} into \eqref{eta:conditional-fourier}. By symmetry in $t$, set $s=\sigma t$ on the positive half-axis. If $\sigma/u\le1$, bound the entire integrand by one. If $\sigma/u>1$, use one on $[0,1]$ and $C[s^{-\ell/2}+(s/n)^{\ell/2}]$ on $(1,\sigma/u]$. This yields
\begin{equation}\label{eta:concentration-integral}
 \begin{aligned}
 &\sup_x\P\{|A_n-x|\le u\mid\mathcal F_{-j}\}\\
 &\quad\le C\frac u\sigma\int_0^{\sigma/u}
       \min\{1,C[s^{-\ell/2}+(s/n)^{\ell/2}]\}\,ds\\ 
 &\quad\le C
 \begin{cases}
  (u/\sigma)^{1/2}+n^{-1/2}(u/\sigma)^{-1/2},&\ell=1,\\
  (u/\sigma)\{1+\log\max\{\sigma/u,1\}\}
       +n^{-1}(u/\sigma)^{-1},&\ell=2,\\
  u/\sigma+n^{-\ell/2}(u/\sigma)^{-\ell/2},&\ell>2.
 \end{cases}
 \end{aligned}
\end{equation}
To control the negative powers of $u/\sigma$ in \eqref{eta:concentration-integral}, increase the half-width as follows. By monotonicity, for every $u\ge0$,
$$
 \begin{aligned}
 \sup_x\P\{|A_n-x|\le u\mid\mathcal F_{-j}\}
 &\le\sup_x\P\{|A_n-x|\le\max\{u,\sigma n^{-1/2}\}
                                  \mid\mathcal F_{-j}\},
 &&\ell=1,2,\\
 \sup_x\P\{|A_n-x|\le u\mid\mathcal F_{-j}\}
 &\le\sup_x\P\{|A_n-x|\le\max\{u,\sigma n^{-\ell/(\ell+2)}\}
                                  \mid\mathcal F_{-j}\},
 &&\ell>2.
 \end{aligned}
$$
Applying \eqref{eta:concentration-integral} to the right-hand sides,
the terms with negative powers are at most
$$
 \begin{cases}
  n^{-1/2}(n^{-1/2})^{-1/2}=n^{-1/4},&\ell=1,\\
  n^{-1}(n^{-1/2})^{-1}=n^{-1/2},&\ell=2,\\
  n^{-\ell/2}(n^{-\ell/(\ell+2)})^{-\ell/2}=n^{-\ell/(\ell+2)},&\ell>2.
 \end{cases}
$$
For $\ell=2$, $1+\tfrac12\log n\le\log(en)$ and $\log(en)\ge1$, so the same logarithmic factor also bounds the contribution from $n^{-1/2}$. Using
$\max\{u/\sigma,n^{-1/2}\}^{1/2}
 \le(u/\sigma)^{1/2}+n^{-1/4}$ and bounding the other maxima
by sums, we obtain, for every $u\ge0$,
\begin{equation}\label{eta:concentration-menu}
 \sup_x\P\{|A_n-x|\le u\mid\mathcal F_{-j}\}\le C
 \begin{cases}
  (u/\sigma)^{1/2}+n^{-1/4},&\ell=1,\\
  (u/\sigma+n^{-1/2})\log(en),&\ell=2,\\
  u/\sigma+n^{-\ell/(\ell+2)},&\ell>2.
 \end{cases}
\end{equation}
Since \eqref{eta:concentration-menu} holds for every $u\ge0$, we may take $u=(m+1)|R_{n,j}|$ and then average over the observations outside $B_j$. The bound is uniform in $x$, so we may take the supremum in \eqref{xref:upper:eta-conditional}.
We now bound the resulting moments of $R_{n,j}$.
The assigned terms in
\eqref{eta:missing-block} have distinct index sets. By
\eqref{xref:upper:canonical-orthogonality},
\eqref{eq:remainder-variance}, and Cauchy--Schwarz across the $m+1$ blocks,
\begin{equation}\label{eta:piece-norms}
 \begin{aligned}
 \sum_{j=1}^{m+1}\E R_{n,j}^2&=\E R_n^2,\\
 \sum_{j=1}^{m+1}\E|R_{n,j}|
 &\le\sum_{j=1}^{m+1}\|R_{n,j}\|_2
 \le\sqrt{m+1}\,\|R_n\|_2\le Cn^{-1/2}.
 \end{aligned}
\end{equation}
For $\ell=1$, Jensen's inequality in each expectation and Cauchy--Schwarz over the $m+1$ blocks yield
$$
 \sum_{j=1}^{m+1}\E\sqrt{|R_{n,j}|/\sigma}
 \le\sum_{j=1}^{m+1}\sqrt{\E|R_{n,j}|/\sigma}
 \le\sqrt{\frac{m+1}{\sigma}\sum_{j=1}^{m+1}\E|R_{n,j}|}
 \le C(\|R_n\|_2/\sigma)^{1/2}\le Cn^{-1/4}.
$$
Take $\ell=1$ when $r=1$, $\ell=2$ when $r=2$, and $\ell=3$ when
$3\le r\le\infty$. Use these moment bounds in
\eqref{xref:upper:eta-conditional} and
\eqref{eta:concentration-menu}.
For $\ell=3$, $n^{-3/5}\le n^{-1/2}$. Putting
\begin{equation}\label{xref:upper:fourth-rates}
 \varepsilon(M)=
 \begin{cases}
  M^{-1/4},&r=1,\\
  M^{-1/2}\log(eM),&r=2,\\
  M^{-1/2},&3\le r\le\infty
 \end{cases}
 \qquad(M\ge1),
\end{equation}
we obtain
\begin{equation}\label{eta:final-bound}
 \eta_n\le C\varepsilon(n).
\end{equation}
For $m\le n<4(m+1)$,
$\eta_n\le1\le2\sqrt{m+1}\,n^{-1/2}$, so
\eqref{eta:final-bound} holds after increasing $C$.

\subsection{Bounding \texorpdfstring{$\delta_n$}{delta\_n}}\label{sec:bound-delta}

To bound the quadratic approximation error $\delta_n$, we expand
$k$ in the orthonormal eigenfunctions $\phi_j$ of $K$:
\begin{equation}\label{eq:spectral}
 k(x,y)=\sum_{j=1}^r\mu_j\phi_j(x)\phi_j(y)
       \quad\hbox{in }L^2(P^2),\qquad
 \sum_{j=1}^r\mu_j^2=\sigma^2.
\end{equation}
Write $T_n=(n-1)U_{n,2}(k)=\frac{2}{n}\sum_{i<j}k(X_i,X_j)$. Since $T_n=\frac{n-1}{n}A_n$, positive scaling gives
\begin{equation}\label{delta:normalized-target}
 \delta_n=\dK\!\left(T_n,\frac{n-1}{n}W\right).
\end{equation}
Fix $x\in\R$. Adding and subtracting $\P(T_n\le x)$ gives
\[
 \begin{aligned}
 |\P(A_n\le x)-\P(W\le x)|
 &\le |\P(A_n\le x)-\P(T_n\le x)|+\dK(T_n,W)\\
 &\le \P\{\mathbf1_{\{A_n\le x\}}\ne\mathbf1_{\{T_n\le x\}}\}+\dK(T_n,W).
 \end{aligned}
\]
If the two indicators differ, $x$ lies between $A_n$ and $T_n$. On $\{|A_n|\le\sigma\sqrt n\}$, a disagreement therefore implies
$|A_n-x|\le |A_n-T_n|=|A_n|/n\le\sigma/\sqrt n$.
All remaining disagreements lie in $\{|A_n|>\sigma\sqrt n\}$. Taking probabilities gives
\begin{equation}\label{delta:sample-window}
 \begin{aligned}
 |\P(A_n\le x)-\P(W\le x)|
 &\le \dK(T_n,W)+\P\{|A_n-x|\le\sigma/\sqrt n\}\\
 &\quad+\P\{|A_n|>\sigma\sqrt n\}.
 \end{aligned}
\end{equation}
For $n\ge4(m+1)$, take $u=\sigma/\sqrt n$ and $\ell=\min\{r,3\}$ in \eqref{eta:concentration-menu} and average over the observations outside $B_j$ for any fixed $j$. The interval probability in \eqref{delta:sample-window} is at most $C\varepsilon(n)$ uniformly in $x$, with $\varepsilon(n)$ as in \eqref{xref:upper:fourth-rates}.
Orthogonality of distinct pairs, as in \eqref{xref:upper:canonical-orthogonality}, and Chebyshev's inequality give
\[
 \E A_n^2=\frac{4\binom n2}{(n-1)^2}\sigma^2=\frac{2n}{n-1}\sigma^2,
 \qquad \P\{|A_n|>\sigma\sqrt n\}\le\frac{2}{n-1}.
\]
Taking the supremum in \eqref{delta:sample-window} and enlarging $C$ for the finitely many $m\le n<4(m+1)$ gives
\begin{equation}\label{delta:sample-comparison}
 \delta_n\le\dK(T_n,W)+C\varepsilon(n),\qquad n\ge m.
\end{equation}
It remains to bound $\dK(T_n,W)$ for finite and infinite spectral rank.

\subsubsection{Finite spectral rank}
Suppose first that $r<\infty$. To bound $\dK(T_n,W)$, we write $T_n$
and $W$ using the same quadratic form. Set
\[
 Y_i=(\phi_1(X_i),\ldots,\phi_r(X_i))^{\mathsf T},\qquad
 \Lambda=\diag(\mu_1,\ldots,\mu_r),\qquad q(y)=y^{\mathsf T}\Lambda y,
\]
and let $Y$ have the same law as $Y_i$. For every $i\ne j$, the spectral identity \eqref{eq:spectral} holds almost surely at $(X_i,X_j)$, so
\begin{equation}\label{idp:common-identity}
 \begin{gathered}
 T_n=\frac2n\sum_{i<j}Y_i^{\mathsf T}\Lambda Y_j
       =q(S_n)-\tr\Lambda-D_n,\\
 S_n=n^{-1/2}\sum_{i=1}^n Y_i,\qquad
 D_n=\frac1n\sum_{i=1}^n\{q(Y_i)-\tr\Lambda\}.
 \end{gathered}
\end{equation}
Let $G=(Z_1,\ldots,Z_r)^{\mathsf T}\sim N_r(0,I_r)$.
Then $W=q(G)-\tr\Lambda$.
Adding $\tr\Lambda$ to both variables in $\dK(T_n,W)$ and applying the triangle inequality gives
\begin{equation}\label{delta:quadratic-split}
 \begin{aligned}
  \dK(T_n,W)&=\dK\{q(S_n)-D_n,q(G)\}\\
 &\le\underbrace{\dK\{q(S_n)-D_n,q(S_n)\}}_{\mathrm I_1}
     +\underbrace{\dK\{q(S_n),q(G)\}}_{\mathrm I_2}.
 \end{aligned}
\end{equation}
\medskip
\noindent\textbf{Step 1. Bound $\mathrm I_2$.}
This term compares the quadratic forms $S_n^{\mathsf T}\Lambda S_n$ and $G^{\mathsf T}\Lambda G$. For each $x$, the set $\{y:q(y)\le x\}$ is a quadratic region. The following lemma compares its probabilities under a normalized sample sum and a standard normal vector, uniformly in $x$.

\begin{lemma}[]\label{lem:qbe}
Fix an integer $M\ge1$. Let $Y_1,\ldots,Y_M$ be i.i.d.\ in $\R^d$, with $\E Y_1=0$,
$\E Y_1Y_1^{\mathsf T}=I_d$, and $\E\|Y_1\|^3<\infty$.
Let $S_M=M^{-1/2}\sum_{i=1}^M Y_i$ and $G\sim N_d(0,I_d)$.
There is a constant $C_d$, depending only on $d$, such that for every
real polynomial $p:\R^d\to\R$ of degree at most two,
\begin{equation}\label{eq:qbe}
 \left|\P\{p(S_M)\le0\}-\P\{p(G)\le0\}\right|
 \le C_d\E\|Y_1\|^3 M^{-1/2}.
\end{equation}
\end{lemma}
Its proof is given in Section~\ref{sec:qbe}.
We verify the mean, covariance, and third-moment conditions for $Y$.
By \eqref{eq:canonical}, $\E[k(X_1,X_2)\mid X_2]=0$. Thus
$$
 \mu_j\E\phi_j(X_1)
 =\E\bigl[\phi_j(X_2)\E\{k(X_1,X_2)\mid X_2\}\bigr]=0.
$$
Since $\mu_j\ne0$, we have $\E Y=0$. Orthonormality yields
$\E YY^{\mathsf T}=I_r$. Because $\mu_j\phi_j(x)=\int k(x,y)\phi_j(y)\,dP(y)$ with $\|\phi_j\|_{L^2(P)}=1$,
Cauchy--Schwarz and Jensen's inequality give, for $P$-a.e. $x$,
$$
 |\mu_j\phi_j(x)|^3
 \le\left(\int k(x,y)^2\,dP(y)\right)^{3/2}
 \le\int |k(x,y)|^3\,dP(y).
$$
Integrate with respect to $P(dx)$ and use $\|k\|_{L^3(P^2)}<\infty$.
H\"older's inequality gives $\|Y\|^3\le\sqrt r\sum_{j=1}^r|\phi_j(X_1)|^3$, so
\begin{equation}\label{idp:feature-third}
 \E\|Y\|^3
 \le\sqrt r\,\E|k(X_1,X_2)|^3
                   \sum_{j=1}^r|\mu_j|^{-3}<\infty.
\end{equation}
Apply Lemma~\ref{lem:qbe} with $d=r$, $M=n$ and $p(y)=q(y)-x$. Since $C_r$ does not depend on $p$, we may take the supremum over $x$. Using \eqref{idp:feature-third}, we obtain
\begin{equation}\label{idp:normal-comparison}
 \begin{aligned}
 \mathrm I_2
 &=\sup_{x\in\R}\left|\P\{q(S_n)\le x\}-\P\{q(G)\le x\}\right|\\
 &\le C\E\|Y\|^3n^{-1/2}\le Cn^{-1/2}.
 \end{aligned}
\end{equation}
\medskip
\noindent\textbf{Step 2. Split $\mathrm I_1$ and bound $\mathrm I_{13}$.}
To bound $\mathrm I_1$ in \eqref{delta:quadratic-split}, we construct an auxiliary i.i.d.\ sample whose distribution replaces the bounded bulk of $Y$ by a matching Gaussian component. For $R_0>0$, put
\[
 \begin{gathered}
 p_0=\P\{\|Y\|\le R_0\},\qquad
 \mathcal P_0=\mathcal L(Y\mid\|Y\|\le R_0),\\
 \bar y_0=\E_{\mathcal P_0}Y,\qquad
 \Sigma_0=\Cov_{\mathcal P_0}(Y),\qquad
 \mathcal G_0=N_r(\bar y_0,\Sigma_0).
 \end{gathered}
\]
Since $p_0\to1$, $\bar y_0\to0$, and $\Sigma_0\to I_r$ as $R_0\to\infty$, fix $R_0$ large enough that $p_0>1/2$ and $\Sigma_0>0$. Let $J=\{i\in\{1,\ldots,n\}:\|Y_i\|\le R_0\}$. Because $Y_1,\ldots,Y_n$ are i.i.d., the indicators $\mathbf1_{\{i\in J\}}=\mathbf1_{\{\|Y_i\|\le R_0\}}$ are independent $\operatorname{Bernoulli}(p_0)$ variables, so
\begin{equation}\label{eq:NJ-binomial}
 N_J=|J|=\sum_{i=1}^n\mathbf1_{\{i\in J\}}
 \sim\operatorname{Binomial}(n,p_0).
\end{equation}
Let $\widetilde Y_1,\ldots,\widetilde Y_n$ be i.i.d.\ with law $\mathcal G_0$, independent of $(Y_1,\ldots,Y_n)$, and define
\[
 Y_i^*=
 \begin{cases}
  \widetilde Y_i,&i\in J,\\
  Y_i,&i\notin J,
 \end{cases}
 \qquad(1\le i\le n),\qquad
 S_n^*=n^{-1/2}\sum_{i=1}^nY_i^*.
\]
The vectors $Y_1^*,\ldots,Y_n^*$ are i.i.d.; because $\widetilde Y_i$ matches the first two moments of $Y_i$ given $\{\|Y_i\|\le R_0\}$ and $Y_i^*=Y_i$ on $\{\|Y_i\|>R_0\}$, they satisfy
\[
 \E Y_i^*=0,\qquad
 \E Y_i^*(Y_i^*)^{\mathsf T}=I_r,\qquad
 \E\|Y_i^*\|^3<\infty.
\]
Replacing the $J$-block terms in $D_n$ by their conditional mean $\E_{\mathcal P_0}q(Y)$ gives the frozen diagonal shift
\[
 \widehat D_n=\frac{N_J}{n}\E_{\mathcal P_0}q(Y)+\frac1n\sum_{i\notin J}q(Y_i)-\tr\Lambda.
\]
By the triangle inequality,
\begin{equation}\label{I1:three-errors}
 \begin{aligned}
 \mathrm I_1={}&\dK\{q(S_n)-D_n,q(S_n)\}\\
 \le{}&
 \underbrace{\dK\{q(S_n)-D_n,q(S_n^*)-\widehat D_n\}}_{\mathrm I_{11}}
 +\underbrace{\dK\{q(S_n^*)-\widehat D_n,q(S_n^*)\}}_{\mathrm I_{12}}
 +\underbrace{\dK\{q(S_n^*),q(S_n)\}}_{\mathrm I_{13}}.
 \end{aligned}
\end{equation}
Applying Lemma~\ref{lem:qbe} to $S_n^*$ and using \eqref{idp:normal-comparison}, we obtain
\begin{equation}\label{I1:sum-comparison}
 \mathrm I_{13}
 \le\dK\{q(S_n^*),q(G)\}+\mathrm I_2\le Cn^{-1/2}.
\end{equation}

\medskip
\noindent\textbf{Step 3. Bound $\mathrm I_{11}$.}
Let $\mathcal F_J=\sigma(J,(Y_i)_{i\notin J})$. Conditionally on $\mathcal F_J$, the vectors $(Y_i)_{i\in J}\sim\mathcal P_0^{\otimes N_J}$ and $(Y_i^*)_{i\in J}\sim\mathcal G_0^{\otimes N_J}$ are independent, while $Y_i^*=Y_i$ for $i\notin J$.
By \eqref{idp:common-identity} and the definition of $\widehat D_n$,
\[
 \begin{aligned}
 n\{q(S_n)-D_n-\tr\Lambda\}&=q\!\left(\sum_{i=1}^n Y_i\right)-\sum_{i\in J}q(Y_i)-\sum_{i\notin J}q(Y_i),\\
 n\{q(S_n^*)-\widehat D_n-\tr\Lambda\}&=q\!\left(\sum_{i=1}^n Y_i^*\right)-N_J\E_{\mathcal P_0}q(Y)-\sum_{i\notin J}q(Y_i).
 \end{aligned}
\]
The last sum is $\mathcal F_J$-measurable and common to both lines. For $N_J\ge2$, dividing by $N_J$ gives the block-rescaled statistics
\[
 Q_J=q\!\left(N_J^{-1/2}\sum_{i=1}^n Y_i\right)-\frac1{N_J}\sum_{i\in J}q(Y_i),\qquad
 Q_J^*=q\!\left(N_J^{-1/2}\sum_{i=1}^n Y_i^*\right)-\E_{\mathcal P_0}q(Y).
\]
Subtracting $\tr\Lambda$ in $\mathrm I_{11}$, conditioning on $\mathcal F_J$, and substituting $b=\{nx+\sum_{i\notin J}q(Y_i)\}/N_J$ on $\{N_J\ge2\}$ yields
\begin{equation}\label{xref:upper:I11-conditioning}
 \begin{aligned}
 \mathrm I_{11}
 &=\sup_{x\in\R}\bigl|\P\{n(q(S_n)-D_n-\tr\Lambda)\le nx\}-\P\{n(q(S_n^*)-\widehat D_n-\tr\Lambda)\le nx\}\bigr|\\
 &\le\P(N_J<2)+\E\Bigl[\mathbf1_{\{N_J\ge2\}}\sup_{b\in\R}\bigl|\P(Q_J\le b\mid\mathcal F_J)-\P(Q_J^*\le b\mid\mathcal F_J)\bigr|\Bigr].
 \end{aligned}
\end{equation}
The next lemma bounds the error when the empirical diagonal of a block is replaced by its mean.

\begin{lemma}\label{lem:diagonal-removal}
Fix integers $r\ge1$ and $M\ge2$, and let $q(y)=y^{\mathsf T}\Lambda y$ on $\R^r$ with $\Lambda=\diag(\mu_1,\ldots,\mu_r)$ and $\mu_1,\ldots,\mu_r\ne0$.
Let $Y_1,\ldots,Y_M$ be i.i.d.\ in $\R^r$ with $\Cov(Y_1)>0$ and $\E\|Y_1\|^4<\infty$.
There is a constant $C$, depending only on $r$, $\Lambda$, and the law of $Y_1$, such that for every $v\in\R^r$,
\begin{equation}\label{eq:diagonal-removal}
 \sup_{b\in\R}\left|
 \begin{aligned}
 &\P\left\{q\left(M^{-1/2}\sum_{i=1}^M(Y_i-\E Y_1)+v\right)
                  -\frac1M\sum_{i=1}^M q(Y_i)\le b\right\}\\
 &-\P\left\{q\left(M^{-1/2}\sum_{i=1}^M(Y_i-\E Y_1)+v\right)
                  -\E q(Y_1)\le b\right\}
 \end{aligned}\right|
 \le C
 \begin{cases}
  M^{-1/4},&r=1,\\
  M^{-1/2}\log(eM),&r=2,\\
  M^{-1/2},&r\ge3.
 \end{cases}
\end{equation}
\end{lemma}
Section~\ref{sec:diagonal-removal-proof} proves Lemma~\ref{lem:diagonal-removal}. For $N_J\ge2$, put $v_J=(N_J\bar y_0+\sum_{i\notin J}Y_i)/\sqrt{N_J}$. Since $Y_i^*=Y_i$ for $i\notin J$, centering the $J$-block sums in $Q_J$ and $Q_J^*$ and introducing the intermediate statistic $\widetilde Q_J$ gives
\[
 \begin{aligned}
 Q_J&=q\!\left(N_J^{-1/2}\sum_{i\in J}(Y_i-\bar y_0)+v_J\right)-\frac1{N_J}\sum_{i\in J}q(Y_i),\\
 \widetilde Q_J&=q\!\left(N_J^{-1/2}\sum_{i\in J}(Y_i-\bar y_0)+v_J\right)-\E_{\mathcal P_0}q(Y),\\
 Q_J^*&=q\!\left(N_J^{-1/2}\sum_{i\in J}(Y_i^*-\bar y_0)+v_J\right)-\E_{\mathcal P_0}q(Y).
 \end{aligned}
\]
Conditionally on $\mathcal F_J$ with $N_J\ge2$, both $N_J$ and $v_J$ are fixed, while $(Y_i)_{i\in J}\sim\mathcal P_0^{\otimes N_J}$ has bounded support and covariance $\Sigma_0>0$. Applying Lemma~\ref{lem:diagonal-removal} with $M=N_J$ and $v=v_J$ yields
\[
 \sup_{b\in\R}\bigl|\P(Q_J\le b\mid\mathcal F_J)-\P(\widetilde Q_J\le b\mid\mathcal F_J)\bigr|\le C\varepsilon(N_J).
\]
Next, conditionally on $\mathcal F_J$ with $N_J\ge2$, the vectors $\Sigma_0^{-1/2}(Y_i-\bar y_0)$ ($i\in J$) are i.i.d.\ with mean zero, covariance $I_r$, and finite third moment, while $N_J^{-1/2}\sum_{i\in J}\Sigma_0^{-1/2}(Y_i^*-\bar y_0)\sim N_r(0,I_r)$. Applying Lemma~\ref{lem:qbe} with $d=r$, $M=N_J$, and $p(z)=q(\Sigma_0^{1/2}z+v_J)-\E_{\mathcal P_0}q(Y)-b$ gives
\[
 \sup_{b\in\R}\bigl|\P(\widetilde Q_J\le b\mid\mathcal F_J)-\P(Q_J^*\le b\mid\mathcal F_J)\bigr|\le CN_J^{-1/2}.
\]
Adding the two bounds yields, on $\{N_J\ge2\}$,
\begin{equation}\label{idp:fourth-block}
 \sup_{b\in\R}\bigl|\P(Q_J\le b\mid\mathcal F_J)-\P(Q_J^*\le b\mid\mathcal F_J)\bigr|
 \le C\varepsilon(N_J).
\end{equation}

To average \eqref{idp:fourth-block} in \eqref{xref:upper:I11-conditioning}, define the event
\[
 \Omega_n=\{N_J\ge\max(2,p_0n/2)\}\in\mathcal F_J.
\]
On $\Omega_n$, we have $N_J\ge p_0n/2$, so $\varepsilon(N_J)\le C\varepsilon(n)$. On $\Omega_n^c$, the conditional probability difference is at most $1$; moreover, for $n\ge4/p_0$, Chernoff's lower-tail bound for \eqref{eq:NJ-binomial} gives $\P(\Omega_n^c)=\P(N_J<p_0n/2)\le e^{-p_0n/8}$, whence $\P(\Omega_n^c)\le Ce^{-cn}$ for all $n$. Since $\Omega_n^c$ is the disjoint union of $\{N_J<2\}$ and $\Omega_n^c\cap\{N_J\ge2\}$, splitting the expectation in \eqref{xref:upper:I11-conditioning} across $\Omega_n$ and $\Omega_n^c$ gives
\begin{equation}\label{idp:create-block}
 \mathrm I_{11}
 \le\P(\Omega_n^c)+C\E[\mathbf1_{\Omega_n}\varepsilon(N_J)]
 \le Ce^{-cn}+C\varepsilon(n)\le C\varepsilon(n).
\end{equation}

\medskip
\noindent\textbf{Step 4. Bound $\mathrm I_{12}$.}
Conditioning on $\mathcal F_J$ by the tower property gives
\[
 \begin{aligned}
 \mathrm I_{12}
 &=\sup_{b\in\R}\bigl|\P\{q(S_n^*)-\widehat D_n\le b\}-\P\{q(S_n^*)\le b\}\bigr|\\
 &=\sup_{b\in\R}\Bigl|\E\bigl[\P\{q(S_n^*)\le b+\widehat D_n\mid\mathcal F_J\}-\P\{q(S_n^*)\le b\mid\mathcal F_J\}\bigr]\Bigr|.
 \end{aligned}
\]
Given $\mathcal F_J$, $\widehat D_n$ is fixed and $S_n^*\sim N_r(a_n,(N_J/n)\Sigma_0)$, where
\[
 a_n=\frac{N_J\bar y_0+\sum_{i\notin J}Y_i}{\sqrt n}
\]
with $N_r(a_n,0)$ denoting the point mass at $a_n$ when $N_J=0$. For deterministic $a\in\R^r$, $\Sigma\ge0$, and $t\in\R$, define
\begin{equation}\label{idp:mixed-cdf}
 F_{a,\Sigma}(t)=\P\bigl\{q(a+\Sigma^{1/2}G)\le t\bigr\},
\end{equation}
where $G\sim N_r(0,I_r)$ as in \eqref{delta:quadratic-split}. Then $\P\{q(S_n^*)\le t\mid\mathcal F_J\}=F_{a_n,(N_J/n)\Sigma_0}(t)$ for $t=b+\widehat D_n$ and $t=b$, so
\begin{equation}\label{eq:I12-exact}
 \mathrm I_{12}
 =\sup_{b\in\R}\Bigl|\E\bigl\{F_{a_n,(N_J/n)\Sigma_0}(b+\widehat D_n)-F_{a_n,(N_J/n)\Sigma_0}(b)\bigr\}\Bigr|.
\end{equation}

Recall $\Omega_n=\{N_J\ge\max(2,p_0n/2)\}$ from Step~3, with $\P(\Omega_n^c)\le Ce^{-cn}$. On $\Omega_n^c$, the covariance $(N_J/n)\Sigma_0$ in \eqref{eq:I12-exact} can vanish or be arbitrarily small, whereas the Gaussian bounds below require a uniform positive definite lower bound. We therefore replace $(N_J/n)\Sigma_0$ by
\[
 \Sigma_n=\max\!\left(\frac{N_J}{n},\frac{p_0}{2}\right)\Sigma_0,
\]
so that
\[
 \frac{p_0}{2}\Sigma_0\le\Sigma_n\le\Sigma_0
 \qquad\text{and}\qquad
 \Sigma_n=\frac{N_J}{n}\Sigma_0\quad\text{on }\Omega_n.
\]
Because $F_{a_n,(N_J/n)\Sigma_0}(t)$ and $F_{a_n,\Sigma_n}(t)$ agree on $\Omega_n$ and take values in $[0,1]$, we have $|F_{a_n,(N_J/n)\Sigma_0}(t)-F_{a_n,\Sigma_n}(t)|\le\mathbf1_{\Omega_n^c}$ for every $t\in\R$. Applying this bound at $t=b+\widehat D_n$ and $t=b$ in \eqref{eq:I12-exact} yields
\begin{equation}\label{I12:conditional-shift}
 \begin{aligned}
 \mathrm I_{12}
 &\le 2\P(\Omega_n^c)+\sup_{b\in\R}\Bigl|\E\bigl\{F_{a_n,\Sigma_n}(b+\widehat D_n)-F_{a_n,\Sigma_n}(b)\bigr\}\Bigr|\\
 &\le Ce^{-cn}+\sup_{b\in\R}\Bigl|\E\bigl\{F_{a_n,\Sigma_n}(b+\widehat D_n)-F_{a_n,\Sigma_n}(b)\bigr\}\Bigr|.
 \end{aligned}
\end{equation}

To bound the supremum in \eqref{I12:conditional-shift}, we write $\widehat D_n=n^{-1}\sum_{i=1}^n V_i$, where
\[
 V_i=\E[q(Y_i)-\tr\Lambda\mid\mathcal F_J]
 =\begin{cases}
  \E_{\mathcal P_0}q(Y)-\tr\Lambda,&\|Y_i\|\le R_0,\\
  q(Y_i)-\tr\Lambda,&\|Y_i\|>R_0.
 \end{cases}
\]
Each $V_i$ depends only on $Y_i$ and satisfies $|V_i|\le C(1+\|Y_i\|^2)$. Thus $V_1,\ldots,V_n$ are i.i.d., and the tower property with \eqref{idp:feature-third} gives
\begin{equation}\label{idp:mixed-moments}
 \E V_i=\E q(Y_i)-\tr\Lambda=\tr\bigl(\Lambda\E[Y_iY_i^{\mathsf T}]\bigr)-\tr\Lambda=0,\qquad
 \E|V_i|^{3/2}\le C(1+\E\|Y_i\|^3)<\infty.
\end{equation}
By the moment inequality of \citet[Theorem~2]{vonBahrEsseen1965},
\begin{equation}\label{eq:sum-moment}
 \E|\widehat D_n|^{3/2}
 \le Cn^{-3/2}\sum_{i=1}^n\E|V_i|^{3/2}\le Cn^{-1/2}.
\end{equation}
We now bound the supremum in \eqref{I12:conditional-shift} separately for $r=1$ and $r\ge2$.

\smallskip
\noindent\emph{Case $r=1$.}
Here $q(y)=\mu_1 y^2$. Fix $b\in\R$, let $G\sim N(0,1)$ be independent of $\mathcal F_J$, and set
\[
 b_1=\min\!\left\{\frac{b}{\mu_1},\frac{b+\widehat D_n}{\mu_1}\right\},\qquad
 b_2=\max\!\left\{\frac{b}{\mu_1},\frac{b+\widehat D_n}{\mu_1}\right\},
\]
so that $b_2-b_1=|\widehat D_n|/|\mu_1|$. Given $\mathcal F_J$, the density of $a_n+\Sigma_n^{1/2}G\sim N(a_n,\Sigma_n)$ is at most $(2\pi\Sigma_n)^{-1/2}\le(\pi p_0\Sigma_0)^{-1/2}$. Because $u\mapsto u^{-1/2}$ is decreasing on $(0,\infty)$,
\[
 \begin{aligned}
 |F_{a_n,\Sigma_n}(b+\widehat D_n)-F_{a_n,\Sigma_n}(b)|
 &=\P\bigl\{b_1\le(a_n+\Sigma_n^{1/2}G)^2\le b_2\,\big|\,\mathcal F_J\bigr\}\\
 &=\int_{[b_1,b_2]\cap(0,\infty)}\frac{d}{du}\P\bigl\{|a_n+\Sigma_n^{1/2}G|\le\sqrt u\,\big|\,\mathcal F_J\bigr\}\,du\\
 &\le\int_{[b_1,b_2]\cap(0,\infty)}\frac{du}{\sqrt{2\pi\Sigma_n u}}\\
 &\le C\int_0^{b_2-b_1} u^{-1/2}\,du
  =2C\left(\frac{|\widehat D_n|}{|\mu_1|}\right)^{1/2}
  \le C|\widehat D_n|^{1/2}.
 \end{aligned}
\]
Taking expectations, taking the supremum over $b\in\R$, and applying \eqref{eq:sum-moment} yields
\begin{equation}\label{xref:upper:rank-one-shift}
 \sup_{b\in\R}\left|\E\bigl\{F_{a_n,\Sigma_n}(b+\widehat D_n)
                         -F_{a_n,\Sigma_n}(b)\bigr\}\right|
 \le C\E|\widehat D_n|^{1/2}
 \le C\bigl(\E|\widehat D_n|^{3/2}\bigr)^{1/3}
 \le Cn^{-1/6}.
\end{equation}

\smallskip
\noindent\emph{Case $r\ge2$.}
A direct absolute-value bound in \eqref{I12:conditional-shift} loses a logarithmic factor when $r=2$ with opposite signs and gives only $O(\E|\widehat D_n|)=O(n^{-1/3})$ when $r\ge3$. We therefore keep the increment signed and isolate its linear term via the following proposition, so that leave-one-out centering can exploit $\E V_i=0$.

\begin{proposition}\label{prop:idp-cusp}
Fix an integer $r\ge2$ and constants $0<c_0<C_0<\infty$. Let $q(y)=y^{\mathsf T}\Lambda y$ on $\R^r$ with $\Lambda=\diag(\mu_1,\ldots,\mu_r)$ and $\mu_1,\ldots,\mu_r\ne0$, and let $F_{a,\Sigma}$ be defined by \eqref{idp:mixed-cdf}. There is a constant $C$, depending only on $r,\Lambda,c_0,C_0$, such that for every $b\in\R$ and $0<\epsilon\le1/4$ there exists a bounded real-valued function $g_{b,\epsilon}(a,\Sigma)$ on
\[
 \{(a,\Sigma):a\in\R^r,\ \Sigma=\Sigma^{\mathsf T}\in\R^{r\times r},\ c_0I_r\le\Sigma\le C_0I_r\}
\]
satisfying, for all $(a,\Sigma),(a',\Sigma')$ in this set and all $d\in\R$,
\begin{equation}\label{cusp:threshold-expansion}
 \left|F_{a,\Sigma}(b+d)-F_{a,\Sigma}(b)
                  -d\,g_{b,\epsilon}(a,\Sigma)\right|
 \le C
 \begin{cases}
  \epsilon+\epsilon^{-1/2}|d|^{3/2},&r=2,\\
  |d|^{3/2},&r\ge3,
 \end{cases}
\end{equation}
and
\begin{equation}\label{cusp:coefficient-bound}
 |g_{b,\epsilon}(a,\Sigma)-g_{b,\epsilon}(a',\Sigma')|
 \le C\bigl(\|a-a'\|+\|\Sigma-\Sigma'\|\bigr)
 \begin{cases}
  \log(e/\epsilon),&r=2,\\
  1,&r\ge3.
 \end{cases}
\end{equation}
\end{proposition}
Proposition~\ref{prop:idp-cusp} is proved in Section~\ref{sec:cusp-proof}. Fix $b\in\R$ and $0<\epsilon\le1/4$. Since $\Sigma_0>0$ and $(p_0/2)\Sigma_0\le\Sigma_n\le\Sigma_0$, evaluating \eqref{cusp:threshold-expansion} at $(a_n,\Sigma_n,\widehat D_n)$ and taking expectations gives
\begin{equation}\label{idp:mixed-shift-error}
 \left|\E\bigl\{F_{a_n,\Sigma_n}(b+\widehat D_n)
                              -F_{a_n,\Sigma_n}(b)\bigr\}\right|
 \le\bigl|\E\{\widehat D_n g_{b,\epsilon}(a_n,\Sigma_n)\}\bigr|
 +C\begin{cases}
  \epsilon+\epsilon^{-1/2}\E|\widehat D_n|^{3/2},&r=2,\\
  \E|\widehat D_n|^{3/2},&r\ge3.
 \end{cases}
\end{equation}
To bound $\E\{\widehat D_n g_{b,\epsilon}(a_n,\Sigma_n)\}$ using $\E V_i=0$, write $a_n=n^{-1/2}\sum_{\ell=1}^n(\mathbf1_{\{\ell\in J\}}\bar y_0+\mathbf1_{\{\ell\notin J\}}Y_\ell)$ and omit observation $i$ from $(a_n,\Sigma_n)$:
\[
 a_n^{(-i)}=\frac1{\sqrt n}\sum_{\ell\ne i}\bigl(\mathbf1_{\{\ell\in J\}}\bar y_0
                +\mathbf1_{\{\ell\notin J\}}Y_\ell\bigr),\qquad
 \Sigma_n^{(-i)}
 =\max\Bigl\{\frac1n\sum_{\ell\ne i}\mathbf1_{\{\ell\in J\}},\,\frac{p_0}{2}\Bigr\}
  \Sigma_0.
\]
Then $(p_0/2)\Sigma_0\le\Sigma_n^{(-i)}\le\Sigma_0$. Since $(a_n^{(-i)},\Sigma_n^{(-i)})$ depends only on $(Y_\ell)_{\ell\ne i}$, it is independent of $V_i$, whence $\E[V_i\,g_{b,\epsilon}(a_n^{(-i)},\Sigma_n^{(-i)})]=0$. Moreover, $a_n-a_n^{(-i)}=n^{-1/2}(\mathbf1_{\{i\in J\}}\bar y_0+\mathbf1_{\{i\notin J\}}Y_i)$ and $t\mapsto\max(t,p_0/2)$ is $1$-Lipschitz, so
\[
 \|a_n-a_n^{(-i)}\|\le\frac{\|\bar y_0\|+\|Y_i\|}{\sqrt n},\qquad
 \|\Sigma_n-\Sigma_n^{(-i)}\|\le\frac{\|\Sigma_0\|}{n}.
\]
By \eqref{cusp:coefficient-bound}, identical distributions across $i$, $|V_1|(1+\|Y_1\|)\le C(1+\|Y_1\|^3)$, and \eqref{idp:feature-third}, we obtain
\begin{equation}\label{idp:signed-cancellation}
 \begin{aligned}
 \bigl|\E\{\widehat D_n g_{b,\epsilon}(a_n,\Sigma_n)\}\bigr|
 &=\left|\frac1n\sum_{i=1}^n\E\bigl[V_i\bigl\{g_{b,\epsilon}(a_n,\Sigma_n)
      -g_{b,\epsilon}(a_n^{(-i)},\Sigma_n^{(-i)})\bigr\}\bigr]\right|\\
 &\le\frac{C}{n}\sum_{i=1}^n\E\bigl[|V_i|\bigl(\|a_n-a_n^{(-i)}\|+\|\Sigma_n-\Sigma_n^{(-i)}\|\bigr)\bigr]
 \begin{cases}
  \log(e/\epsilon),&r=2,\\
  1,&r\ge3
 \end{cases}\\
 &\le Cn^{-1/2}\E\bigl\{|V_1|(1+\|Y_1\|)\bigr\}
 \begin{cases}
  \log(e/\epsilon),&r=2,\\
  1,&r\ge3
 \end{cases}\\
 &\le Cn^{-1/2}
 \begin{cases}
  \log(e/\epsilon),&r=2,\\
  1,&r\ge3.
 \end{cases}
 \end{aligned}
\end{equation}
Substituting \eqref{idp:signed-cancellation} and \eqref{eq:sum-moment} into \eqref{idp:mixed-shift-error}, and taking $\epsilon=\min(n^{-1/3},1/4)$ when $r=2$, yields
\begin{equation}\label{xref:upper:high-shift}
 \begin{aligned}
 \sup_{b\in\R}\left|\E\bigl\{F_{a_n,\Sigma_n}(b+\widehat D_n)
                              -F_{a_n,\Sigma_n}(b)\bigr\}\right|
 &\le C
 \begin{cases}
  \epsilon+n^{-1/2}\epsilon^{-1/2}+n^{-1/2}\log(e/\epsilon),&r=2,\\
  n^{-1/2},&r\ge3
 \end{cases}\\
 &\le C
 \begin{cases}
  n^{-1/3},&r=2,\\
  n^{-1/2},&r\ge3.
 \end{cases}
 \end{aligned}
\end{equation}
Combining \eqref{xref:upper:rank-one-shift} and \eqref{xref:upper:high-shift} in \eqref{I12:conditional-shift} proves
\begin{equation}\label{xref:upper:diagonal-final}
 \mathrm I_{12}\le Ce^{-cn}+Cn^{-\min\{r,3\}/6}\le Cn^{-\min\{r,3\}/6}.
\end{equation}
\medskip
\noindent\textbf{Step 5. Combine the bounds.}
Substitute \eqref{idp:create-block}, \eqref{xref:upper:diagonal-final}
and \eqref{I1:sum-comparison} into \eqref{I1:three-errors}.
Then use \eqref{idp:normal-comparison} in
\eqref{delta:quadratic-split}. By \eqref{xref:upper:fourth-rates}, $\varepsilon(n)\le Cn^{-\min\{r,3\}/6}$. Hence
\begin{equation}\label{finite:final-bound}
 \dK(T_n,W)\le\mathrm I_1+\mathrm I_2
 \le\mathrm I_{11}+\mathrm I_{12}+\mathrm I_{13}+\mathrm I_2
 \le Cn^{-\min\{r,3\}/6},\qquad r<\infty.
\end{equation}

\subsubsection{Infinite spectral rank}
For $r=\infty$, set $\Phi=k/\sigma$. Then $\Phi$ is symmetric and canonical, with $\E\Phi(X_1,X_2)^2=1$, $\E|\Phi(X_1,X_2)|^3<\infty$, and thirteenth eigenvalue $\mu_{13}/\sigma\ne0$. Put
\[
 \Phi_1(x)=\left\{\int\Phi(x,y)^2\,dP(y)\right\}^{1/2}.
\]
By conditional Jensen's inequality,
\begin{equation}\label{inf:row-third}
 \E\Phi_1(X_1)^3
 =\E\!\left\{\E[\Phi(X_1,X_2)^2\mid X_1]\right\}^{3/2}
 \le\E|\Phi(X_1,X_2)|^3<\infty.
\end{equation}
Since $T_n/(2\sigma)=n^{-1}\sum_{1\le i<j\le n}\Phi(X_i,X_j)$ and $W/(2\sigma)=\sum_{j=1}^\infty\{\mu_j/(2\sigma)\}(Z_j^2-1)$, positive scaling and Theorem~1.1 of \citet{BW2002} applied to $\Phi$ give
\begin{equation}\label{inf:bw-moment-bound}
 \begin{aligned}
 \dK(T_n,W)
 &=\dK\!\left(\frac{T_n}{2\sigma},\frac{W}{2\sigma}\right)\\
 &\le C\Biggl\{
  \E\!\left[\Phi_1(X_1)^2\min\!\left\{1,\frac{\Phi_1(X_1)^2}{n}\right\}\right]
  +\E\!\left[\Phi(X_1,X_2)^2\min\!\left\{1,\frac{\Phi(X_1,X_2)^2}{n^2}\right\}\right]\\
 &\qquad\quad
  +\frac{\E|\Phi(X_1,X_2)|^3}{n}+\frac1n\Biggr\}\\
 &\le C\left\{\frac{\E\Phi_1(X_1)^3}{\sqrt n}+\frac{2\E|\Phi(X_1,X_2)|^3}{n}+\frac1n\right\}
  \le Cn^{-1/2},
 \end{aligned}
\end{equation}
where the second inequality uses $\min\{1,u^2\}\le u$ ($u\ge0$) and the last uses \eqref{inf:row-third}.

\medskip
Combining \eqref{finite:final-bound} and \eqref{inf:bw-moment-bound} in \eqref{delta:sample-comparison}, together with $\varepsilon(n)\le Cn^{-\min\{r,3\}/6}$ from \eqref{xref:upper:fourth-rates}, yields
\begin{equation}\label{delta:final-bound}
 \delta_n\le C
 \begin{cases}
  n^{-1/6},&r=1,\\
  n^{-1/3},&r=2,\\
  n^{-1/2},&3\le r\le\infty.
 \end{cases}
\end{equation}
Finally, substituting \eqref{eta:final-bound} and \eqref{delta:final-bound} into \eqref{eq:main-split} proves Theorem~\ref{thm:upper}.
\end{proof}

\section{Proof of Theorem~\ref{thm:sharpness}}
\label{lower:membedding}\label{lower:section}

\begin{proof}
Fix $m$, $r$, and a positive sequence $\rho_n=o(n^{-\min\{r,3\}/6})$ as in
Theorem~\ref{thm:sharpness}. We construct a probability law $P$ and a symmetric
kernel $H$ of order $m$ and spectral rank $r$ such that
\[
 \limsup_{n\to\infty}\frac{\dK\bigl(n\{U_{n,m}(H)-\theta\},W\bigr)}{\rho_n}=\infty.
\]

\subsection{Construction of the U-statistic}\label{lower:construction}
Let $(b_j)_{j\ge1}$ be a strictly increasing sequence with $b_j\ge8$, to be chosen below, and set $p_j=2^{-3j}/b_j^3$. Let $\xi_1,\xi_2,\ldots$ be i.i.d.\ with
\begin{equation}\label{lower:common-law}
 \P\{\xi_i=b_j\}=\P\{\xi_i=-b_j\}=p_j/2\quad(j\ge1),\qquad
 \P\{\xi_i=0\}=1-\sum_{j=1}^\infty p_j.
\end{equation}
Since $b_j\ge8$, $\sum_{j=1}^\infty p_j\le 8^{-3}/7<1$, so \eqref{lower:common-law} defines a probability law. It is direct to verify that
\begin{equation}\label{lower:law-moments}
 \E|\xi_i|^3=\sum_{j=1}^\infty p_jb_j^3=\frac17,\qquad
 \nu=\E\xi_i^2=\sum_{j=1}^\infty\frac{2^{-3j}}{b_j}\le\frac1{56}.
\end{equation}
Let $(G_{ai})_{i\ge1,\,1\le a\le r}$ be independent standard normal random variables, independent of $(\xi_i)_{i\ge1}$, and define $X_i=(X_{ia})_{1\le a\le r}$ by
\begin{equation}\label{lower:common-law-vector}
 X_{i1}=\frac{\xi_i+G_{1i}}{\sqrt{1+\nu}},\qquad X_{ia}=G_{ai}\quad(2\le a\le r).
\end{equation}
Then $P=\mathcal L(X_1)$ is a probability law on $\R^r$ for finite $r$, and on $\R^\N$ for $r=\infty$, with independent centered coordinates satisfying $\E[X_{1a}X_{1b}]=\mathbf1_{\{a=b\}}$.

Now we construct a U-statistic with kernel $H$ of order $m$ and spectral rank $r$. For $r<\infty$, fix any $\mu_1,\ldots,\mu_r\in\R\setminus\{0\}$. For $r=\infty$, take
\[
 \mu_1=1,\qquad \mu_a=2^{-a}\quad(a\ge2).
\]
Define the symmetric kernels by
\begin{equation}\label{lower:embedding}
 \begin{aligned}
 g(x,y)&=\sum_{a=1}^r\mu_a x_a y_a,\\
 H(x_1,\ldots,x_m)
 &=\binom{m}{2}^{-1}\sum_{1\le s<t\le m}g(x_s,x_t).
 \end{aligned}
\end{equation}
When $r=\infty$, $\sum_a|\mu_a|\E|X_{1a}X_{2a}|\le\sum_a|\mu_a|<\infty$, so the series for $g$ converges absolutely $P^2$-a.e.\ by Tonelli's theorem; set $g(x,y)=0$ wherever absolute convergence fails. The statistic we construct is
\begin{equation}\label{lower:exactembedding}
 \begin{aligned}
 U_{n,m}(H)
 &=\frac1{\binom{n}{m}\binom{m}{2}}
   \sum_{1\le i_1<\cdots<i_m\le n}
        \sum_{1\le s<t\le m}g(X_{i_s},X_{i_t})\\
 &=\binom{n}{2}^{-1}\sum_{1\le i<\ell\le n}g(X_i,X_\ell)
 =U_{n,2}(g),\qquad n\ge m,
 \end{aligned}
\end{equation}
since each pair $\{i,\ell\}$ appears in $\binom{n-2}{m-2}$ subsets of size $m$.

We verify that the moment condition, Hoeffding rank, and spectrum of $U_{n,m}(H)$ satisfy the conditions in Theorem~\ref{thm:sharpness}. By independence and zero mean of the coordinates,
\[
 \E H(x,X_2,\ldots,X_m)=0,\qquad
 \E H(x,y,X_3,\ldots,X_m)=\binom m2^{-1}g(x,y)
\]
for $P$-a.e.\ $x$ and $P^2$-a.e.\ $(x,y)$. Substitution in \eqref{eq:projection} gives
\begin{equation}\label{lower:embedding-projections}
 \theta=0,\qquad h_1=0,\qquad
 h_2(x,y)=\binom{m}{2}^{-1}g(x,y),\qquad k(x,y)=g(x,y)
 \quad P^2\text{-a.e.}
\end{equation}
In particular,
\[
 \|h_2\|_{L^2(P^2)}^2
 =\binom{m}{2}^{-2}\sum_{a=1}^r\mu_a^2>0.
\]
Thus $U_{n,m}(H)$ is degenerate and $H$ has Hoeffding rank two. For each coordinate function, orthonormality gives
\[
 \int g(x,y)y_a\,dP(y)
 =\sum_{b=1}^r\mu_bx_b\E(X_{1b}X_{1a})=\mu_ax_a.
\]
Any $f\in L^2(P)$ orthogonal to all coordinate functions satisfies $Kf=0$, passing to the $L^2(P^2)$ limit when $r=\infty$, so $(\mu_a)_{a=1}^r$ are all the nonzero eigenvalues, with multiplicity. Also, Minkowski's inequality and \eqref{lower:law-moments} give
\begin{equation}\label{lower:H-moments}
 \|H\|_{L^3(P^m)}\le \|g\|_{L^3(P^2)}
   \le \sum_{a=1}^r|\mu_a|\|X_{1a}X_{2a}\|_3
   = \sum_{a=1}^r|\mu_a|\bigl(\E|X_{1a}|^3\bigr)^{2/3}<\infty.
\end{equation}
By \eqref{lower:exactembedding}, \eqref{lower:embedding-projections}, and \eqref{eq:target},
\[
 A_n=nU_{n,2}(g),\qquad R_n=0,\qquad \Delta_n=\dK(A_n,W),\qquad n\ge m.
\]

We choose the integers $n_j$ recursively. At step $j$, all pairs $(b_i,p_i)$, $i<j$, are fixed. Define $b_j$ and $p_j$ from $n_j$ by
\begin{equation}\label{lower:choice-parameters}
 b_j=
 \begin{cases}
  2^{-j}(4n_j)^{1/3},&r=1,2,\\
  8\sqrt{n_j},&3\le r\le\infty,
 \end{cases}
 \qquad
 p_j=\frac{2^{-3j}}{b_j^3}.
\end{equation}
For fixed $j$, \eqref{lower:choice-parameters} and the assumption on $\rho_n$ allow us to choose $n_j\ge m$ sufficiently large that $b_j\ge8$, both $(n_j)$ and $(b_j)$ are strictly increasing,
\begin{equation}\label{lower:choice-rate}
 n_j^{\min\{r,3\}/6}\rho_{n_j}
 \le2^{-2j\min\{r,3\}},
\end{equation}
\begin{equation}\label{lower:choice-moments}
 1+\sum_{i<j}p_i b_i^4
 \le
 \begin{cases}
  \displaystyle
  \frac{2^{-6j}n_j^{1/3}}{(\log n_j)^2},
  &r=1,2,\\[7pt]
  2^{-2j}n_j^{1/4},
  &3\le r\le\infty,
 \end{cases}
\end{equation}
and, for every $i<j$,
\begin{equation}\label{lower:choice-future}
 \max\{n_i p_j,\;p_jb_j^2\}
 \le2^{-(j-i)}
 \begin{cases}
  b_i^4/n_i^2,&r=1,2,\\
  (n_ip_i)^2,&3\le r\le\infty.
 \end{cases}
\end{equation}
In particular, \eqref{lower:choice-moments} implies
\begin{equation}\label{lower:common-moment-errors}
 \begin{cases}
  \displaystyle
  \sqrt{\frac{1+\sum_{i<j}p_ib_i^4}{n_j}}\log n_j
  \le 2^{-3j}n_j^{-1/3},&r=1,2,\\[10pt]
  \displaystyle
  \frac{(1+\sum_{i<j}p_ib_i^4)^2}{n_j}
  \le 2^{-4j}n_j^{-1/2}
  \quad\text{and}\quad
  \sqrt{n_j}\ge 2^{4j},&3\le r\le\infty.
 \end{cases}
\end{equation}
For later use at sample size $n_j$, put
\begin{equation}\label{lower:tail-defs}
 q_{>j}=\sum_{i>j}p_i,\qquad
 \nu_{<j}=\sum_{i<j}p_ib_i^2,\qquad
 \nu_{>j}=\sum_{i>j}p_ib_i^2,
\end{equation}
and
\begin{equation}\label{lower:common-events}
 E_{0j}=\bigl\{\max_{i\le n_j}|\xi_i|<b_j\bigr\},\qquad
 E_{1j}=\bigl\{\#\{i\le n_j:|\xi_i|=b_j\}=1,\quad
                        \max_{i\le n_j}|\xi_i|\le b_j\bigr\}.
\end{equation}
By \eqref{lower:choice-parameters},
\begin{equation}\label{lower:atom-scales}
 n_jp_j=
 \begin{cases}
  1/4,&r=1,2,\\
  2^{-3j}/(512\sqrt{n_j}),&3\le r\le\infty,
 \end{cases}
 \qquad
 \frac{b_j^2}{n_j}=
 \begin{cases}
  4^{2/3}2^{-2j}n_j^{-1/3},&r=1,2,\\
  64,&3\le r\le\infty.
 \end{cases}
\end{equation}
Summing \eqref{lower:choice-future} over $i>j$ gives
\begin{equation}\label{lower:law-tails}
 \max\{n_jq_{>j},\,\nu_{>j}\}
 \le
 \begin{cases}
  4^{4/3}2^{-4j}n_j^{-2/3},&r=1,2,\\
  2^{-6j}/(512^2 n_j),&3\le r\le\infty.
 \end{cases}
\end{equation}
By independence,
\begin{equation}\label{lower:common-counts}
 \begin{gathered}
 \P(E_{0j})=(1-p_j-q_{>j})^{n_j},\qquad
 \P(E_{1j})=n_jp_j(1-p_j-q_{>j})^{n_j-1},\\
 \P\bigl((E_{0j}\cup E_{1j})^c\bigr)
 \le n_jq_{>j}+\binom{n_j}{2}p_j^2.
 \end{gathered}
\end{equation}
With $(n_j)$ and $(b_j)$ chosen above, we will prove in Sections~\ref{lower:finite-parameters} and~\ref{lower:infinite} that
\begin{equation}\label{lower:choice-lower-bound}
 \dK(A_{n_j},W)
 \ge c\,2^{-j\min\{r,3\}}n_j^{-\min\{r,3\}/6}
\end{equation}
for all sufficiently large $j$, where $c>0$ is independent of $j$.


\subsection{Finite spectral rank}\label{lower:finite-parameters}
We prove \eqref{lower:choice-lower-bound} for $r<\infty$.
Take $(n_j)$ and $(b_j)$ from \eqref{lower:choice-parameters}.
By \eqref{lower:common-law-vector} and \eqref{lower:exactembedding}, the statistic has the common form
\begin{equation}\label{lower:finite-representation} 
 \begin{aligned}
 A_{n_j}&=\frac2{n_j-1}\sum_{i<\ell}g(X_i,X_\ell)\\
 &=\frac2{n_j-1}\left\{
 \frac{\mu_1}{1+\nu}\sum_{i<\ell}(\xi_i+G_{1i})(\xi_\ell+G_{1\ell})
 +\sum_{a=2}^r\mu_a\sum_{i<\ell}G_{ai}G_{a\ell}\right\}.
 \end{aligned}
\end{equation}
Put
\begin{equation}\label{lower:finite-sums}
 S_{\xi,j}=n_j^{-1/2}\sum_{i=1}^{n_j}\xi_i,\qquad
 D_{\xi,j}=\frac1{n_j}\sum_{i=1}^{n_j}\xi_i^2-\nu,\qquad
 G_{a0,j}=n_j^{-1/2}\sum_{i=1}^{n_j}G_{ai}
 \quad(1\le a\le r).
\end{equation}
The following decomposition expresses $A_{n_j}$ in terms of these variables.

\begin{lemma}\label{lem:lower-gaussian-decomposition}
For the observations in \eqref{lower:common-law-vector} and fixed
$r<\infty$, there is a remainder $\mathcal R_{n_j}$ such that
\begin{equation}\label{lower:sampleidentity}
 A_{n_j}+\sum_{a=1}^r\mu_a
 =\frac{\mu_1}{1+\nu}(S_{\xi,j}+G_{10,j})^2
  +\sum_{a=2}^r\mu_aG_{a0,j}^2
  -\frac{\mu_1D_{\xi,j}}{1+\nu}+\mathcal R_{n_j}.
\end{equation}
The vector $(G_{10,j},\ldots,G_{r0,j})$ consists of independent standard
normal variables. It is independent of
$(\xi_1,\ldots,\xi_{n_j},\mathcal R_{n_j})$. Moreover,
\begin{equation}\label{lower:errorLone}
 \E|\mathcal R_{n_j}|\le\|\mathcal R_{n_j}\|_2\le Cn_j^{-1/2},\qquad \E S_{\xi,j}^2=\nu.
\end{equation}
Here $C>0$ does not depend on $j$.
\end{lemma}
Its proof is given in Section~\ref{sec:lower-gaussian-decomposition}.

\subsubsection{\texorpdfstring{$r =1$ and $r=2$}{r = 1 and r = 2}}\label{lower:low-rank}

First suppose that all $r$ eigenvalues are positive. Since
\[
 W+\sum_{a=1}^r\mu_a=\sum_{a=1}^r\mu_aZ_a^2>0
 \quad\text{almost surely},
\]
we have
\begin{equation}\label{lower:endpoint-target}
 \dK(A_{n_j},W)
 \ge \P\left\{A_{n_j}\le-\sum_{a=1}^r\mu_a\right\}.
\end{equation}

To bound the probability in \eqref{lower:endpoint-target} via \eqref{lower:sampleidentity}, we first prove
\begin{equation}\label{xref:lower12:endpoint-event}
 \P\left\{
 \begin{aligned}
 &D_{\xi,j}\ge2\cdot4^{-1/3}2^{-2j}n_j^{-1/3},\qquad |S_{\xi,j}|\le1,\\
 &|\mathcal R_{n_j}|
 \le\frac{\mu_1\,4^{-1/3}2^{-2j}}{2(1+\nu)n_j^{1/3}}
 \end{aligned}
 \right\}\ge c>0.
\end{equation}
We then bound the conditional Gaussian probability in \eqref{lower:sampleidentity} on this event.

For the condition on $D_{\xi,j}$, consider $E_{1j}$ in \eqref{lower:common-events}. By \eqref{lower:atom-scales}--\eqref{lower:common-counts},
\[
 \P(E_{1j})=n_jp_j(1-p_j-q_{>j})^{n_j-1}
 =\frac14\Bigl(1-\frac1{4n_j}-q_{>j}\Bigr)^{n_j-1}
 \longrightarrow\frac{e^{-1/4}}4.
\]

We next calculate the conditional mean and variance of $D_{\xi,j}$ on $E_{1j}$.
Given the exceptional index and its sign, the other $n_j-1$ scalar observations
are independent with law $\xi_1\mid\{|\xi_1|<b_j\}$, whose second and fourth moments are $\nu_{<j}/(1-p_j-q_{>j})$ and $\sum_{i<j}p_i b_i^4/(1-p_j-q_{>j})$, respectively.
The square sum has the same conditional law for every exceptional index and sign.
Using \eqref{lower:atom-scales}, we obtain for large $j$
\begin{equation}\label{xref:lower12:conditional-diagonal-mean}
 \begin{aligned}
 \E[D_{\xi,j}\mid E_{1j}]
 &=4^{2/3}2^{-2j}n_j^{-1/3}
   +(1-n_j^{-1})\frac{\nu_{<j}}{1-p_j-q_{>j}}-\nu\\
 &=3\cdot4^{-1/3}2^{-2j}n_j^{-1/3}
   -\nu_{>j}
   +\nu_{<j}\frac{p_j+q_{>j}-n_j^{-1}}{1-p_j-q_{>j}},\\
 \Var(D_{\xi,j}\mid E_{1j})
 &\le\frac{\sum_{i<j}p_i b_i^4}{n_j(1-p_j-q_{>j})}
 \le\frac2{n_j}\left(1+\sum_{i<j}p_i b_i^4\right).
 \end{aligned}
\end{equation}
Here $p_j+q_{>j}=O(n_j^{-1})$ and $n_j^{-1}=o(2^{-2j}n_j^{-1/3})$, while $\nu_{>j}=o(2^{-2j}n_j^{-1/3})$ by \eqref{lower:law-tails} and $(1+\sum_{i<j}p_i b_i^4)/n_j=o(2^{-4j}n_j^{-2/3})$ by \eqref{lower:common-moment-errors}.
Substituting these bounds into \eqref{xref:lower12:conditional-diagonal-mean} yields
\[
 \E[D_{\xi,j}\mid E_{1j}]
 =3\cdot4^{-1/3}2^{-2j}n_j^{-1/3}
       +o(2^{-2j}n_j^{-1/3}),\qquad
 \Var(D_{\xi,j}\mid E_{1j})=o(2^{-4j}n_j^{-2/3}).
\]
Chebyshev's inequality therefore implies
\[
 \P\{D_{\xi,j}\ge2\cdot4^{-1/3}2^{-2j}n_j^{-1/3}\mid E_{1j}\}
 \longrightarrow1.
\]
Combining this limit with the asymptotic for $\P(E_{1j})$ gives
\begin{equation}\label{lower:positivefluctuation}
 \liminf_{j\to\infty}
 \P\{D_{\xi,j}\ge2\cdot4^{-1/3}2^{-2j}n_j^{-1/3}\}
 \ge\frac{e^{-1/4}}4.
\end{equation}

It remains to incorporate the events for $S_{\xi,j}$ and $\mathcal R_{n_j}$
in \eqref{xref:lower12:endpoint-event}.
Chebyshev's and Markov's inequalities, together with
\eqref{lower:errorLone} and \eqref{lower:law-moments}, yield
\[
 \P(|S_{\xi,j}|>1)\le\nu\le\frac1{56},\qquad
 \P\left\{|\mathcal R_{n_j}|>
 \frac{\mu_1\,4^{-1/3}2^{-2j}}{2(1+\nu)n_j^{1/3}}\right\}
 \le C2^{2j}n_j^{-1/6}\longrightarrow0.
\]
The low-rank case of \eqref{lower:choice-moments} yields $2^{2j}n_j^{-1/6}\le 2^{-j}/\log n_j$. By a union bound and \eqref{lower:positivefluctuation}, the liminf in \eqref{xref:lower12:endpoint-event} is at least $e^{-1/4}/4-1/56>0$.

We now return to the probability in \eqref{lower:endpoint-target}.
On the event in \eqref{xref:lower12:endpoint-event}, it suffices for
$A_{n_j}\le-\sum_{a=1}^r\mu_a$ that
\begin{equation}\label{xref:lower12:endpoint-ellipsoid}
 \frac{\mu_1}{1+\nu}(S_{\xi,j}+G_{10,j})^2
 +\sum_{a=2}^r\mu_aG_{a0,j}^2
 \le\frac{\mu_1\,4^{-1/3}2^{-2j}}{(1+\nu)n_j^{1/3}}.
\end{equation}
Indeed, substitution into \eqref{lower:sampleidentity} gives
\[
 A_{n_j}+\sum_{a=1}^r\mu_a
 \le
 \frac{\mu_1\,4^{-1/3}2^{-2j}}{(1+\nu)n_j^{1/3}}
 \left(1-2+\frac12\right)<0.
\]

Let $w_j=C_0^{-1}2^{-j}n_j^{-1/6}$, with $C_0>0$ chosen large enough that
\[
 C_0^{-2}\left(\frac{\mu_1}{1+\nu}+\sum_{a=2}^r\mu_a\right)
 \le\frac{\mu_1\,4^{-1/3}}{1+\nu}.
\]
The cube $|S_{\xi,j}+G_{10,j}|\le w_j$, $|G_{a0,j}|\le w_j$ for $2\le a\le r$ then lies in the ellipsoid in \eqref{xref:lower12:endpoint-ellipsoid}.

On the event in \eqref{xref:lower12:endpoint-event}, $|S_{\xi,j}|\le1$, so the cube lies in $[-2,2]^r$ for all large $j$. By Lemma~\ref{lem:lower-gaussian-decomposition}, integrating the standard normal density over this cube gives
\[
 \begin{aligned}
 &\P\!\left\{A_{n_j}\le-\sum_{a=1}^r\mu_a
                       \,\middle|\,S_{\xi,j},D_{\xi,j},\mathcal R_{n_j}\right\}\\
 &\quad\ge
 \P\!\left\{
 \begin{gathered}
 |S_{\xi,j}+G_{10,j}|\le w_j,\\
 |G_{a0,j}|\le w_j,\quad 2\le a\le r
 \end{gathered}
 \,\middle|\,S_{\xi,j},D_{\xi,j},\mathcal R_{n_j}\right\}\\
 &\quad\ge
 \left(2w_j
       \inf_{|x|\le2}\frac{e^{-x^2/2}}{\sqrt{2\pi}}\right)^r
 \ge c_1\,2^{-jr}n_j^{-r/6}.
 \end{aligned}
\]
Integrate this bound on the event in \eqref{xref:lower12:endpoint-event}, whose probability is bounded below by a positive constant. By \eqref{lower:endpoint-target},
\begin{equation}\label{lower:endpointbound}
 \begin{aligned}
 \dK(A_{n_j},W)
 &\ge\P\left\{A_{n_j}\le-\sum_{a=1}^r\mu_a\right\}\\
 &\ge c\,2^{-jr}n_j^{-r/6}.
 \end{aligned}
\end{equation}

If all $\mu_a<0$, the negated kernel has positive weights. Applying \eqref{lower:endpointbound} to $-A_{n_j}$ and $-W$ gives $\dK(A_{n_j},W)=\dK(-A_{n_j},-W)\ge c2^{-jr}n_j^{-r/6}$.

\medskip

Suppose $r=2$ and $\mu_1\mu_2<0$. If $\mu_1<0$, replace the kernel and
target by their negatives. Simultaneous reflection preserves the
Kolmogorov distance and leaves the rare atoms in the first coordinate.
We may therefore take $\mu_1>0>\mu_2$.
Put $\eta=-\mu_2/\mu_1$.
Positive scaling reduces the proof to eigenvalues $(1,-\eta)$.
Then $W=Z_1^2-\eta Z_2^2+\eta-1$. The density of $Z_1^2-\eta Z_2^2$ has a logarithmic singularity at zero, so we evaluate both distribution functions at $\eta-1$. We prove
\begin{equation}\label{lower:mixed-target}
 \left|\P(A_{n_j}\le\eta-1)-\P(W\le\eta-1)\right|
 \ge c2^{-2j}n_j^{-1/3}.
\end{equation}
By \eqref{lower:sampleidentity},
\begin{equation}\label{lower:mixed-exact}
 A_{n_j}-(\eta-1)
 =\frac{(S_{\xi,j}+G_{10,j})^2}{1+\nu}
   -\eta G_{20,j}^2-\frac{D_{\xi,j}}{1+\nu}+\mathcal R_{n_j}.
\end{equation}
Set
\begin{equation}\label{lower:t-def}
 t=\frac{b_j^2}{(1+\nu)n_j}=\frac{4^{2/3}2^{-2j}}{(1+\nu)n_j^{1/3}}\longrightarrow0.
\end{equation}
The identities in \eqref{lower:atom-scales} give
\[
 n_jp_j=\frac14,\qquad
 \frac{b_j}{\sqrt{(1+\nu)n_j}}=\sqrt t,\qquad
 \frac{p_jb_j^2}{1+\nu}=\frac t4.
\]
We compare \eqref{lower:mixed-exact} with
\begin{equation}\label{lower:poisson-model}
 \begin{gathered}
 {N_{\mathrm P}}\sim\operatorname{Poisson}(\tfrac14),\qquad
 S=\sum_{\ell=1}^{N_{\mathrm P}}\epsilon_\ell,\qquad
 \P(\epsilon_\ell=1)=\P(\epsilon_\ell=-1)=\tfrac12,\\
 T_t^*=
 \left(\sqrt{1-t/4}\,Z_1+\sqrt t\,S\right)^2
                 -\eta Z_2^2-t({N_{\mathrm P}}-\tfrac14).
 \end{gathered}
\end{equation}
Here $N_{\mathrm P}$, the signs $(\epsilon_\ell)$, and $Z_1,Z_2$ are independent. The following lemma controls the comparison error.

\begin{lemma}\label{lem:lower-poisson-comparison}
Use the construction in \eqref{lower:common-law} with eigenvalues
$(1,-\eta)$ and the parameters chosen in
\eqref{lower:choice-parameters}--\eqref{lower:choice-future}.
For all large $j$,
\begin{equation}\label{lower:poisson-comparison}
 \left|\P(A_{n_j}\le\eta-1)-\P(T_t^*\le0)\right|
 \le C\{2^{-j}t+t^2\log(e/t)\}=o(t).
\end{equation}
The constant does not depend on $j$.
\end{lemma}
Its proof is given in Section~\ref{sec:lower-poisson-comparison-proof}.

By \eqref{lower:poisson-comparison}, it remains to prove
\[
 |\P(T_t^*\le0)-\P(W\le\eta-1)|\ge ct.
\]
For $a>0$ and $b,u\in\R$, put
\begin{equation}\label{lower:Fab-def}
 F_{a,b}(u)=\P\{(\sqrt a Z_1+b)^2-\eta Z_2^2\le u\}.
\end{equation}
Then $\P(W\le\eta-1)=F_{1,0}(0)$.
Conditioning on ${N_{\mathrm P}},S$ in \eqref{lower:poisson-model} gives
\begin{equation}\label{lower:mixed-conditional-cdf}
 \begin{aligned}
 &\P(T_t^*\le0)-\P(W\le\eta-1)\\
 &=\{\E F_{1-t/4,\sqrt tS}(0)-F_{1,0}(0)\}\\
 &\quad+\E\!\left[
 F_{1-t/4,\sqrt tS}\bigl(t({N_{\mathrm P}}-\tfrac14)\bigr)
                  -F_{1-t/4,\sqrt tS}(0)\right].
 \end{aligned}
\end{equation}
The following expansion estimates these two differences.

\begin{lemma}\label{lem:lower-gaussian-cusp}
For fixed $\eta>0$ there is a constant $d=d(\eta)\in\R$ such that, uniformly for
$a\in[1/2,3/2]$, $|b|\le1$, and $0<|u|\le1/2$,
\begin{equation}\label{lower:cusp-expansion}
 \begin{aligned}
 F_{a,b}(u)-F_{a,b}(0)
 &=\frac{u\log(1/|u|)}{2\pi\sqrt\eta}+du\\
 &\quad+O\!\left((|a-1|+b^2)|u|\log\frac e{|u|}
                       +|u|^{3/2}\right).
 \end{aligned}
\end{equation}
The function $F_{a,b}(0)$ is smooth, even in $b$, and satisfies
\begin{equation}\label{lower:heat}
 \partial_aF_{a,b}(0)=\tfrac12\partial_b^2F_{a,b}(0).
\end{equation}
\end{lemma}
Its proof is given in Section~\ref{sec:lower-gaussian-cusp-proof}.

We apply Lemma~\ref{lem:lower-gaussian-cusp} on $\{N_{\mathrm P}\le t^{-1/8}\}$, where for large $j$ its parameter bounds follow from
\[
 |S|\le {N_{\mathrm P}},\qquad
 \sqrt t\,|S|\le t^{3/8},\qquad
 t|{N_{\mathrm P}}-\tfrac14|\le t^{7/8}+t/4.
\]
The omitted tail satisfies
\[
 \E[(1+{N_{\mathrm P}})^4;\,{N_{\mathrm P}}>t^{-1/8}]
 \le e^{-t^{-1/8}}\E[(1+{N_{\mathrm P}})^4e^{N_{\mathrm P}}]=o(t^2).
\]
For the first difference in \eqref{lower:mixed-conditional-cdf}, since $F_{a,b}(0)$ is even in $b$ and $\E S^2=\E N_{\mathrm P}=1/4$, Taylor's formula gives
\begin{align}
 \E F_{1-t/4,\sqrt tS}(0)-F_{1,0}(0)
 &=-\frac t4\partial_aF_{1,0}(0)
   +\frac t8\partial_b^2F_{1,0}(0)+O(t^2)\notag\\
 &=\frac t8\underbrace{\{
 \partial_b^2F_{1,0}(0)-2\partial_aF_{1,0}(0)\}}_{=0\text{ by }\eqref{lower:heat}}
   +O(t^2)=O(t^2).
 \label{xref:lower12:zero-threshold-expansion}
\end{align}
The Taylor remainder on $\{N_{\mathrm P}\le t^{-1/8}\}$ has expectation at most $Ct^2\E(1+S^4)$.

For the second difference in \eqref{lower:mixed-conditional-cdf},
substitute
\[
 (a,b,u)=(1-t/4,\sqrt tS,t(N_{\mathrm P}-\tfrac14))
\]
into \eqref{lower:cusp-expansion} on $\{N_{\mathrm P}\le t^{-1/8}\}$.
Since $|N_{\mathrm P}-1/4|\ge1/4$, the expected remainder on this event is at most
\[
 Ct^2\log(e/t)\E(1+N_{\mathrm P})^4
 +Ct^{3/2}\E|N_{\mathrm P}-\tfrac14|^{3/2}=o(t).
\]
Using $\log|t(N_{\mathrm P}-1/4)|=\log t+\log|N_{\mathrm P}-1/4|$, we obtain
\begin{align}
 &\E\!\left[
 F_{1-t/4,\sqrt tS}\bigl(t({N_{\mathrm P}}-\tfrac14)\bigr)
                    -F_{1-t/4,\sqrt tS}(0)\right]\notag\\
 &\quad=t\Bigl\{\frac{\log(1/t)}{2\pi\sqrt\eta}+d\Bigr\}\underbrace{\E(N_{\mathrm P}-\tfrac14)}_{=0}\notag\\
 &\qquad\quad-\frac{t}{2\pi\sqrt\eta}\E[({N_{\mathrm P}}-\tfrac14)\log|{N_{\mathrm P}}-\tfrac14|]
                    +O\{t^{3/2}+t^2\log(1/t)\}\notag\\
 &\quad=-\frac{t}{2\pi\sqrt\eta}\E[({N_{\mathrm P}}-\tfrac14)\log|{N_{\mathrm P}}-\tfrac14|]+o(t).
 \label{xref:lower12:singular-expression}
\end{align}
Substituting this identity and
\eqref{xref:lower12:zero-threshold-expansion} into
\eqref{lower:mixed-conditional-cdf} gives
\begin{equation}\label{lower:poisson-coefficient}
 \P(T_t^*\le0)-\P(W\le\eta-1)
 =-\frac{t}{2\pi\sqrt\eta}
     \E[({N_{\mathrm P}}-\tfrac14)\log|{N_{\mathrm P}}-\tfrac14|]+o(t).
\end{equation}
For ${N_{\mathrm P}}\ge2$, both $N_{\mathrm P}-1/4$ and $\log|N_{\mathrm P}-1/4|$ are positive.
Keeping only the terms ${N_{\mathrm P}}=0,1$ yields
\begin{equation}\label{lower:positive-coefficient}
 \begin{aligned}
 \E[({N_{\mathrm P}}-\tfrac14)\log|{N_{\mathrm P}}-\tfrac14|]
 &\ge\frac{e^{-1/4}}4
       \{\log4+\tfrac34\log(\tfrac34)\}\\
 &=\frac{e^{-1/4}}{16}\log 108>0.
 \end{aligned}
\end{equation}
Combining \eqref{lower:poisson-comparison},
\eqref{lower:poisson-coefficient}, and
\eqref{lower:positive-coefficient} proves \eqref{lower:mixed-target}.
Indeed, for all large $j$,
\begin{equation}\label{lower:mixed-distance}
 \begin{aligned}
 \dK(A_{n_j},W)
 &\ge |\P(A_{n_j}\le\eta-1)-\P(W\le\eta-1)|\\
 &\ge |\P(T_t^*\le0)-\P(W\le\eta-1)|\\
 &\quad-|\P(A_{n_j}\le\eta-1)-\P(T_t^*\le0)|\\
 &\ge\frac{t}{2\pi\sqrt\eta}
       \E[({N_{\mathrm P}}-\tfrac14)\log|{N_{\mathrm P}}-\tfrac14|]-o(t)\\
 &\ge c_1t\ge c\,2^{-2j}n_j^{-1/3}.
 \end{aligned}
\end{equation}
Here $t=\frac{4^{2/3}}{1+\nu}\,2^{-2j}n_j^{-1/3}>2^{-2j}n_j^{-1/3}$ by \eqref{lower:t-def} and \eqref{lower:law-moments}. Reversing the positive rescaling and, when necessary, the reflection gives the same distance bound for the original eigenvalues $(\mu_1,\mu_2)$.

\subsubsection{\texorpdfstring{$3\le r<\infty$}{3 ≤ r < ∞}}\label{lower:high-rank}
We prove $\dK(A_{n_j},W)\ge c2^{-3j}n_j^{-1/2}$ by choosing a fixed
nonzero real $f\in C_c^\infty(\R)$ such that
\begin{equation}\label{lower:high-test-goal}
 |\E f(A_{n_j})-\E f(W)|\ge c2^{-3j}n_j^{-1/2}.
\end{equation}
Integration by parts gives $\E f(A_{n_j})-\E f(W)=-\int_\R f'(x)\{\P(A_{n_j}\le x)-\P(W\le x)\}\,dx$, so
\begin{equation}\label{lower:BV}
 \dK(A_{n_j},W)
 \ge\frac{|\E f(A_{n_j})-\E f(W)|}
             {\int_\R|f'(x)|\,dx}.
\end{equation}
For a fixed $f\in C_c^\infty(\R)$, split the expectation according to $E_{0j}$, $E_{1j}$ and their complement. In \eqref{lower:common-counts} use $n_jp_j=2^{-3j}/(512\sqrt{n_j})$ and $n_jq_{>j}\le2^{-6j}/(512^2n_j)$. Both estimates involve only the scalar atoms and therefore hold for $r=\infty$ as well. This gives
\begin{equation}\label{lower:rarecounts}
 \begin{aligned}
 \P(E_{0j})
 &=1-\frac{2^{-3j}}{512\sqrt{n_j}}+O(2^{-6j}/n_j),\\
 \P(E_{1j})
 &=\frac{2^{-3j}}{512\sqrt{n_j}}+O(2^{-6j}/n_j),\\
 \P((E_{0j}\cup E_{1j})^c)
 &\le n_jq_{>j}+\binom{n_j}{2}p_j^2=O(2^{-6j}/n_j).
 \end{aligned}
\end{equation}
Since $f$ is bounded,
\begin{equation}\label{lower:high-expectation-split}
 \begin{aligned}
 \E f(A_{n_j})-\E f(W)
 &=\P(E_{0j})\{\E[f(A_{n_j})\mid E_{0j}]-\E f(W)\}\\
 &\quad+\P(E_{1j})\{\E[f(A_{n_j})\mid E_{1j}]-\E f(W)\}
       +O(2^{-6j}/n_j).
 \end{aligned}
\end{equation}
In \eqref{lower:high-expectation-split}, the first conditional expectation requires error $o(2^{-3j}n_j^{-1/2})$; the second requires only $o(1)$.
Conditional on $E_{0j}$, the $X_i$ remain i.i.d., and each $\xi_i$ has law
$\xi_1\mid\{|\xi_1|<b_j\}$.
The first coordinate of $X_i$ has variance
\begin{equation}\label{lower:rarevariance}
 \begin{aligned}
 v_j&=\frac{1+\nu_{<j}/(1-p_j-q_{>j})}{1+\nu},\\
 v_j-1
 &=\frac{-p_jb_j^2-\nu_{>j}+(p_j+q_{>j})\nu}
         {(1+\nu)(1-p_j-q_{>j})}\\
 &=-\frac{2^{-3j}}{8(1+\nu)\sqrt{n_j}}
       +o(2^{-3j}n_j^{-1/2}).
 \end{aligned}
\end{equation}
Here $p_jb_j^2=2^{-3j}/(8\sqrt{n_j})$,
$\nu_{>j}\le2^{-6j}/(512^2n_j)$, and
$p_j+q_{>j}=o(2^{-3j}n_j^{-1/2})$.
The conditional law is centrally symmetric, with covariance
$\diag(v_j,1,\ldots,1)$ and
\[
 \E[\|X_1\|^4\mid E_{0j}]
 \le C\left(1+\sum_{i<j}p_i b_i^4\right).
\]
Its centered Gaussian quadratic form has the same law as
\[
 W+\mu_1(v_j-1)(Z_1^2-1).
\]
We compare $A_{n_j}$ with this form using the following lemma.

\begin{lemma}\label{lem:lower-smooth-comparison}
Fix a finite dimension $r$, a real diagonal matrix $\Lambda$, and a constant $K>0$.
Let $Y\in\R^r$ satisfy $Y\overset d=-Y$, with covariance $\Sigma$ satisfying $\|\Sigma\|\le K$ and
$\E\|Y\|^4<\infty$.
For any integer $n\ge2$, independent copies $Y_1,\ldots,Y_n$, and
$G_\Sigma\sim N_r(0,\Sigma)$, every $f\in C_b^4(\R)$ satisfies
\begin{equation}\label{lower:smoothbound}
 \begin{aligned}
 &\left|\E f\left(\frac2{n-1}
       \sum_{1\le i<\ell\le n}Y_i^{\mathsf T}\Lambda Y_\ell\right)
       -\E f\{G_\Sigma^{\mathsf T}\Lambda G_\Sigma
                    -\tr(\Lambda\Sigma)\}\right|\\
 &\quad\le\frac{C(1+\E\|Y\|^4)^2}{n}
       \left(\|f''\|_\infty
                       +\|f^{(4)}\|_\infty\right).
 \end{aligned}
\end{equation}
The constant depends only on $r$, $\Lambda$, and $K$.
\end{lemma}
Its proof is given in Section~\ref{sec:lower-smooth-proof}.

For the conditional law on $E_{0j}$, \eqref{lower:common-moment-errors} gives
\begin{equation}\label{lower:high-moment-error}
 \frac{C(1+\sum_{i<j}p_i b_i^4)^2}{n_j}
 \le C2^{-4j}n_j^{-1/2}
 =o(2^{-3j}n_j^{-1/2}).
\end{equation}
Apply Lemma~\ref{lem:lower-smooth-comparison} with $n=n_j$ and
$\Lambda=\diag(\mu_1,\ldots,\mu_r)$, then use Taylor's formula:
\begin{equation}\label{lower:rarezerocase}
 \begin{aligned}
 \E[f(A_{n_j})\mid E_{0j}]-\E f(W)
 &=\E\!\left[f\{W+\mu_1(v_j-1)(Z_1^2-1)\}-f(W)\right]
                    +o(2^{-3j}n_j^{-1/2})\\
 &=-\frac{2^{-3j}\mu_1}{8(1+\nu)\sqrt{n_j}}
       \E[(Z_1^2-1)f'(W)]+o(2^{-3j}n_j^{-1/2}).
 \end{aligned}
\end{equation}
The Taylor remainder is $O((v_j-1)^2)$ because
$\E(Z_1^2-1)^2=2$.

On $E_{1j}$, exchangeability allows us to fix the exceptional index as $n_j$. For a fixed sign $s\in\{-1,1\}$, condition on
\[
 E_{1j}^{(s)}=E_{1j}\cap\{\xi_{n_j}=s b_j\}.
\]
Under this conditioning, $X_1,\ldots,X_{n_j-1}$ are independent with common law $\mathcal L(X_1\mid |\xi_1|<b_j)$.
Put
\[
 S_{n_j-1}=(n_j-1)^{-1/2}\sum_{i<n_j}X_i.
\]
Using \eqref{lower:finite-representation} and separating the pairs
containing $X_{n_j}$ gives
\begin{equation}\label{xref:lower3:one-spike-pairs}
 \begin{aligned}
 A_{n_j}
 &=\frac2{n_j-1}\sum_{i<\ell<n_j}X_i^{\mathsf T}\Lambda X_\ell
   +\frac2{n_j-1}X_{n_j}^{\mathsf T}\Lambda\sum_{i<n_j}X_i\\
 &=S_{n_j-1}^{\mathsf T}\Lambda S_{n_j-1}
 -\frac1{n_j-1}\sum_{i<n_j}X_i^{\mathsf T}\Lambda X_i\\
 &\quad+\frac2{\sqrt{n_j-1}}
 X_{n_j}^{\mathsf T}\Lambda S_{n_j-1}.
 \end{aligned}
\end{equation}
Under the single-observation law $\mathcal L(X_1\mid |\xi_1|<b_j)$, the third absolute moment of $\xi_1$ is at most $(1/7)/(1-p_j-q_{>j})\le2/7$ for large $j$. The third moment of $\|X_1\|$ is therefore uniformly bounded. For fixed $t\in\R^r$, Taylor expansion yields
\begin{equation}\label{xref:lower3:old-row-cf}
 \E\!\left[e^{it^{\mathsf T}X_1/\sqrt{n_j-1}}\mid |\xi_1|<b_j\right]
 =1-\frac{\|t\|^2+(v_j-1)t_1^2}{2(n_j-1)}
       +O((n_j-1)^{-3/2}).
\end{equation}
By conditional independence, the characteristic function of $S_{n_j-1}$ given $E_{1j}^{(s)}$ is the $(n_j-1)$st power of \eqref{xref:lower3:old-row-cf}. Since $v_j\to1$, it converges to $e^{-\|t\|^2/2}$. Hence $S_{n_j-1}$ converges under this conditional law to $Z\sim N_r(0,I_r)$.

For the empirical quadratic term, the same conditional product law and the fourth-moment bound $\E[\|X_1\|^4\mid |\xi_1|<b_j]\le C(1+\sum_{i<j}p_ib_i^4)$ yield
\begin{equation}\label{xref:lower3:old-row-variance}
 \begin{aligned}
 &\E\!\left[\frac1{n_j-1}\sum_{i<n_j}X_i^{\mathsf T}\Lambda X_i
     \,\middle|\, E_{1j}^{(s)}\right]\\
 &\qquad=\E[X_1^{\mathsf T}\Lambda X_1\mid |\xi_1|<b_j]
    =\tr\Lambda+\mu_1(v_j-1)\longrightarrow\tr\Lambda,\\
 &\Var\!\left(\frac1{n_j-1}\sum_{i<n_j}X_i^{\mathsf T}\Lambda X_i
     \,\middle|\, E_{1j}^{(s)}\right)\\
 &\qquad=\frac{\Var(X_1^{\mathsf T}\Lambda X_1\mid |\xi_1|<b_j)}{n_j-1}
    \le\frac{C(1+\sum_{i<j}p_ib_i^4)}{n_j-1}\longrightarrow0.
 \end{aligned}
\end{equation}
The variance tends to zero by \eqref{lower:choice-moments}. Thus, under the conditional law given $E_{1j}^{(s)}$,
\begin{equation}\label{xref:lower3:old-row-joint-limit}
 \left(S_{n_j-1},
 \frac1{n_j-1}\sum_{i<n_j}X_i^{\mathsf T}\Lambda X_i\right)
 \Rightarrow(Z,\tr\Lambda).
\end{equation}
On $E_{1j}^{(s)}$, $\xi_{n_j}=8s\sqrt{n_j}$. The Gaussian part of $X_{n_j}/\sqrt{n_j-1}$ tends to zero in probability under the same conditional law, so
\[
 \frac{X_{n_j}}{\sqrt{n_j-1}}
 \xrightarrow{\P}
 \left(\frac{8s}{\sqrt{1+\nu}},0,\ldots,0\right)^{\mathsf T}.
\]
Substitution in \eqref{xref:lower3:one-spike-pairs} yields $W+16s\mu_1 Z_1/\sqrt{1+\nu}$ in the limit. The linear term uses the same $Z_1$ as $\mu_1(Z_1^2-1)$ in $W$. Reflection $Z_1\mapsto-Z_1$ leaves $W$ unchanged, so both signs give the same law. Averaging over the sign and using exchangeability of the exceptional index gives
\begin{equation}\label{lower:rareonecase}
 \begin{gathered}
 A_{n_j}\mid E_{1j}\Rightarrow
 W+\frac{16\mu_1}{\sqrt{1+\nu}}Z_1,\\
 \E[f(A_{n_j})\mid E_{1j}]-\E f(W)
 =\E\!\left[f\left(W+\frac{16\mu_1}{\sqrt{1+\nu}}Z_1\right)-f(W)\right]+o(1).
 \end{gathered}
\end{equation}

Substituting \eqref{lower:rarecounts}, \eqref{lower:rarezerocase}, and
\eqref{lower:rareonecase} into \eqref{lower:high-expectation-split}, and writing $1/8=64/512$,
yields
\begin{equation}\label{lower:rarebias}
 \E f(A_{n_j})-\E f(W)
 =\frac{2^{-3j}}{512\sqrt{n_j}}B_f
       +o(2^{-3j}n_j^{-1/2}),
\end{equation}
where
\begin{equation}\label{xref:lower3:bias-coefficient}
 \begin{aligned}
 B_f&=\E f\left(W+\frac{16\mu_1}{\sqrt{1+\nu}}Z_1\right)-\E f(W)\\
 &\quad-\frac{64\mu_1}{1+\nu}\E[(Z_1^2-1)f'(W)].
 \end{aligned}
\end{equation}
Thus \eqref{lower:high-test-goal} follows once $B_f\ne0$ for one
fixed real $f\in C_c^\infty(\R)$.

We first evaluate $B_f$ for $f(x)=\cos(ux)$, then apply a smooth cutoff to obtain a compactly supported $f$ with $B_f>0$. Set $\beta=16\mu_1/\sqrt{1+\nu}$. Integrating with respect to $Z_1$ gives
\[
\begin{aligned}
\E e^{iu(\mu_1 Z_1^2+\beta Z_1)}
 &=\exp\!\left(-\frac{u^2\beta^2}{2(1-2iu\mu_1)}\right)\E e^{iu\mu_1 Z_1^2},\\
\E[(Z_1^2-1)e^{iu\mu_1 Z_1^2}]
 &=\frac{2iu\mu_1}{1-2iu\mu_1}\E e^{iu\mu_1 Z_1^2}.
\end{aligned}
\]
Since $W-\mu_1 Z_1^2$ is independent of $Z_1$, multiply each identity by $\E e^{iu(W-\mu_1 Z_1^2)}$ to average over the other coordinates. Substitute into the formula for $B_f$ and take real parts to obtain
\begin{equation}\label{lower:rarecf}
 \begin{aligned}
 B_{\cos(u\,\cdot\,)}
 =\operatorname{Re}\!\left[\E e^{iuW}\left\{
 \exp\!\left(-\frac{128u^2\mu_1^2}{(1+\nu)(1-2iu\mu_1)}\right)
 -1+\frac{128u^2\mu_1^2}{(1+\nu)(1-2iu\mu_1)}
 \right\}\right].
 \end{aligned}
\end{equation}
Since $\E e^{iuW}\to1$, Taylor's formula gives
\[
 \lim_{u\to0}\frac{B_{\cos(u\,\cdot\,)}}{u^4}
 =\frac12\left(\frac{128\mu_1^2}{1+\nu}\right)^2>0.
\]
Fix a sufficiently small $u>0$, so $B_{\cos(u\,\cdot\,)}>0$.
Choose a real $\chi\in C_c^\infty(\R)$ equal to one near zero.
Then
\[
 \begin{aligned}
 B_{\chi(\,\cdot\,/R)\cos(u\,\cdot\,)}
 &\longrightarrow B_{\cos(u\,\cdot\,)}>0,\\
 \{\chi(x/R)\cos(ux)\}'
 &=R^{-1}\chi'(x/R)\cos(ux)-u\chi(x/R)\sin(ux).
 \end{aligned}
\]
The first limit follows by dominated convergence and
$R^{-1}\E|Z_1^2-1|\to0$ for the additional derivative term.
For a sufficiently large fixed $R$, take
$f(x)=\chi(x/R)\cos(ux)$. Then $f$ is real, compactly supported, and $B_f>0$.
For this $f$, \eqref{lower:rarebias} proves
\eqref{lower:high-test-goal}. Returning to \eqref{lower:BV},
\begin{equation}\label{lower:high-distance}
 \begin{aligned}
 \dK(A_{n_j},W)
 &\ge\frac{|\E f(A_{n_j})-\E f(W)|}
               {\int_\R|f'(x)|\,dx}\\
 &\ge\frac{|B_f|}{1024\int_\R|f'(x)|\,dx}
             2^{-3j}n_j^{-1/2}
 \ge c2^{-3j}n_j^{-1/2}.
 \end{aligned}
\end{equation}

\Needspace{10\baselineskip}
\subsection{Infinite spectral rank}\label{lower:infinite}
For $r=\infty$, it suffices to prove \eqref{lower:choice-lower-bound} for one spectrum. With $\mu_1=1$ and $\mu_a=2^{-a}$ for $a\ge2$, we can use the lower endpoint of $W$, since
\begin{equation}\label{lower:infiniteendpoint}
 W+\frac32=Z_1^2+\sum_{a=2}^\infty2^{-a}Z_a^2>0
 \quad\text{almost surely},\qquad
 \P(W\le-3/2)=0.
\end{equation}
The series is finite almost surely because its expectation is $3/2$.
Split the statistic as
\[
 \begin{aligned}
 A_{n_j}&=A_{n_j,1}+A_{n_j,\mathrm{tail}},\\
 A_{n_j,1}&=\frac2{n_j-1}\sum_{i<\ell}X_{i1}X_{\ell1},\\
 A_{n_j,\mathrm{tail}}
 &=\frac2{n_j-1}\sum_{i<\ell}\sum_{a=2}^\infty2^{-a}G_{ai}G_{a\ell}.
 \end{aligned}
\]
The first coordinate is independent of all tail coordinates. In the tail, the products $G_{ai}G_{a\ell}$ are centered and uncorrelated for distinct $(a,\{i,\ell\})$. Summing their variances and passing to the $L^2$ limit gives
\begin{equation}\label{xref:lower3:tail-variance}
 \begin{aligned}
 \E A_{n_j,\mathrm{tail}}&=0,\\
 \E A_{n_j,\mathrm{tail}}^2
 &=\binom{n_j}{2}\left(\frac{2}{n_j-1}\right)^2\sum_{a=2}^\infty4^{-a}
 =\frac{2n_j}{n_j-1}\cdot\frac1{12}
 =\frac{n_j}{6(n_j-1)}\le\frac13.
 \end{aligned}
\end{equation}
Hence, by Chebyshev's inequality,
\begin{equation}\label{lower:tailprobability}
 \P(A_{n_j,\mathrm{tail}}\le1)
 =1-\P(A_{n_j,\mathrm{tail}}>1)
 \ge1-\E A_{n_j,\mathrm{tail}}^2\ge\frac23,
\end{equation}
and \eqref{lower:infiniteendpoint} together with independence of $A_{n_j,1}$ and $A_{n_j,\mathrm{tail}}$ yields
\begin{equation}\label{lower:tail-reduction}
 \dK(A_{n_j},W)
 \ge\P(A_{n_j}\le-3/2)
 \ge\P(A_{n_j,1}\le-5/2)\P(A_{n_j,\mathrm{tail}}\le1)
 \ge\frac23\P(A_{n_j,1}\le-5/2).
\end{equation}
It remains to prove
\begin{equation}\label{lower:infinite-first-target}
 \P(A_{n_j,1}\le-5/2)\ge c2^{-3j}n_j^{-1/2}.
\end{equation}

Apply the one-coordinate case of Lemma~\ref{lem:lower-gaussian-decomposition}
to $A_{n_j,1}$, with coefficient $\mu_1=1$. Denoting the resulting remainder by $\mathcal R_{n_j,1}$ gives
\begin{equation}\label{lower:infinite-residual}
 \begin{aligned}
 A_{n_j,1}
 &=\frac{(S_{\xi,j}+G_{10,j})^2-D_{\xi,j}}{1+\nu}-1+\mathcal R_{n_j,1},\\
 \E\mathcal R_{n_j,1}^2&\le Cn_j^{-1},\qquad
 G_{10,j}\perp(S_{\xi,j},D_{\xi,j},\mathcal R_{n_j,1}).
 \end{aligned}
\end{equation}
We first prove the joint estimate
\begin{equation}\label{xref:lower3:forcing-event}
 \P\{D_{\xi,j}\ge4,\ |S_{\xi,j}|\le9,\ |\mathcal R_{n_j,1}|\le1\}
 \ge c2^{-3j}n_j^{-1/2}.
\end{equation}
The probabilities in \eqref{lower:rarecounts} use the scalar atom law, which is the same here as in the finite high-rank construction. On $E_{1j}$ the exceptional atom contributes $b_j^2/n_j=64$ to the second moment. Thus
\[
 \P(E_{1j})=\frac{2^{-3j}}{512\sqrt{n_j}}+O(2^{-6j}/n_j),
 \qquad D_{\xi,j}\ge\frac{b_j^2}{n_j}-\nu=64-\nu>4.
\]
By exchangeability, fix the exceptional value as
$\xi_{n_j}=\pm8\sqrt{n_j}$.
Given $\xi_{n_j}=\pm b_j$ with fixed sign and $E_{1j}$, the other observations are independent and symmetric, with second moment $\nu_{<j}/(1-p_j-q_{>j})$. Thus
\[
 \begin{aligned}
 S_{\xi,j}&=\pm8+n_j^{-1/2}\sum_{i<n_j}\xi_i,\\
 \E\!\left[\left(n_j^{-1/2}\sum_{i<n_j}\xi_i\right)^2\,\middle|\,E_{1j},\,\xi_{n_j}=\pm b_j\right]
 &=\frac{n_j-1}{n_j}\frac{\nu_{<j}}{1-p_j-q_{>j}}\le2\nu
 \quad\text{for all large }j.
 \end{aligned}
\]
Chebyshev's inequality gives, for either sign and every exceptional index,
\begin{equation}\label{xref:lower3:mean-event}
 \P(|S_{\xi,j}|\le9\mid E_{1j})\ge1-2\nu\ge\frac34.
\end{equation}
By \eqref{lower:common-moment-errors}, $\sqrt{n_j}\ge2^{4j}$, so $2^{3j}/\sqrt{n_j}\le2^{-j}\to0$.
Using the second moment in \eqref{lower:infinite-residual}, we obtain
\begin{equation}\label{xref:lower3:residual-event-error}
 \P(|\mathcal R_{n_j,1}|>1)
 \le\E\mathcal R_{n_j,1}^2\le Cn_j^{-1}
 =o(2^{-3j}n_j^{-1/2}).
\end{equation}
The conditional bound in \eqref{xref:lower3:mean-event} and the remainder bound in \eqref{xref:lower3:residual-event-error} prove \eqref{xref:lower3:forcing-event}, since
\[
 \begin{aligned}
 \P\{D_{\xi,j}\ge4,\ |S_{\xi,j}|\le9,\ |\mathcal R_{n_j,1}|\le1\}
 &\ge\frac34\P(E_{1j})-\P(|\mathcal R_{n_j,1}|>1)\\
 &\ge c2^{-3j}n_j^{-1/2}.
 \end{aligned}
\]

On the event in \eqref{xref:lower3:forcing-event}, $|S_{\xi,j}+G_{10,j}|\le1$ implies, by
\eqref{lower:infinite-residual},
\[
 A_{n_j,1}\le\frac{1-4}{1+\nu}-1+1
 =-\frac3{1+\nu}<-\frac52.
\]
Here $\nu\le1/56$.
The independence in \eqref{lower:infinite-residual} gives
\[
 \begin{aligned}
 \P(|S_{\xi,j}+G_{10,j}|\le1\mid S_{\xi,j},D_{\xi,j},\mathcal R_{n_j,1})
 &=\int_{-S_{\xi,j}-1}^{-S_{\xi,j}+1}\frac{e^{-x^2/2}}{\sqrt{2\pi}}\,dx\\
 &\ge\frac{2e^{-50}}{\sqrt{2\pi}}
 \qquad(|S_{\xi,j}|\le9).
 \end{aligned}
\]
Taking expectations over \eqref{xref:lower3:forcing-event} proves
\eqref{lower:infinite-first-target}.
Substituting \eqref{lower:infinite-first-target} into \eqref{lower:tail-reduction} yields
\begin{equation}\label{xref:lower3:infinite-distance}
 \dK(A_{n_j},W)\ge c2^{-3j}n_j^{-1/2}.
\end{equation}

\subsection{Completion of the proof}\label{lower:completion}
The bounds \eqref{lower:endpointbound}, \eqref{lower:mixed-distance},
\eqref{lower:high-distance}, and \eqref{xref:lower3:infinite-distance}
prove \eqref{lower:choice-lower-bound} for every spectral rank.
Since $(P,H)$ is determined before sampling and does not depend on $n$,
\eqref{lower:choice-rate} and \eqref{lower:choice-lower-bound} yield
\begin{equation}\label{lower:choice-ratio}
 \frac{\dK(A_{n_j},W)}{\rho_{n_j}}
 \ge c\,\frac{2^{-j\min\{r,3\}}}
 {n_j^{\min\{r,3\}/6}\rho_{n_j}}
 \ge c\,2^{j\min\{r,3\}}\longrightarrow\infty.
\end{equation}
Since $\Delta_{n_j}=\dK(A_{n_j},W)$ by \eqref{lower:embedding-projections} and \eqref{lower:exactembedding}, it follows that $\limsup_{n\to\infty}\Delta_n/\rho_n=\infty$.
This proves Theorem~\ref{thm:sharpness}.
\end{proof}

\Needspace{8\baselineskip}
\section{Auxiliary estimates}
\label{sec:pair-proof}\label{sec:preliminaries}

\subsection{Proof of Proposition~\ref{eta:bg-cf}}
\label{sec:bg-cf-proof}
\begin{proof}
We prove \eqref{eta:bg-cf-statement} by applying the characteristic-function bound of \citet{BG1999} to \eqref{eta:conditional-leading}.
Fix $j$ and condition on $\mathcal F_{-j}$, where $|B_j|\ge\lfloor n/(m+1)\rfloor\ge4$ by \eqref{eta:blocks}.
Partition $B_j=B_j'\sqcup B_j''$ with $|B_j'|=\lfloor|B_j|/2\rfloor$, and put $g(x)=\sum_{v\notin B_j}k(x,X_v)$.
Then the middle sum in \eqref{eta:conditional-leading} splits as
\[
 \sum_{u\in B_j}\sum_{v\notin B_j}k(X_u,X_v)
 =\sum_{u\in B_j'}g(X_u)+\sum_{u\in B_j''}g(X_u),
\]
while the outside-pair sum is fixed.
Thus $(16\ell^2)^{-1}\frac{n-1}{2\sigma}A_n$ has the form (1.13) of \citet{BG1999} with kernel $\widetilde k=k/(16\ell^2\sigma)$, and their group-size condition holds because
\[
 \frac{|B_j|}{4}\le\left\lfloor\frac{|B_j|}{2}\right\rfloor
                  \le\frac{|B_j|}{2},\qquad |B_j|\ge4.
\]

The kernel $k/\sigma$ is canonical with unit $L^2(P^2)$ norm, and conditional Jensen's inequality gives
\begin{equation}\label{xref:aux:bg-row-moment}
 \E\!\left[\bigl\{\E[\widetilde k(X_1,X_2)^2\mid X_1]\bigr\}^{3/2}\right]
 \le\E|\widetilde k(X_1,X_2)|^3
 \le\frac{\E|k(X_1,X_2)|^3}{\sigma^3}<\infty.
\end{equation}
Choose a version of $k$ with canonical sections for every $x$, as required in (1.2) of \citet{BG1999}, by setting $k=0$ whenever either argument lies in the $P$-null set of its nonintegrable or noncanonical sections; its sampled values, moments, and integral operator are unchanged almost surely.

By the ordering of the eigenvalues,
\[
 0<\frac{|\mu_\ell|}{\sigma}
 \le\frac{|\mu_i|}{\sigma}\le1\qquad(1\le i\le\ell).
\]
Apply Lemma~5.3 of \citet{BG1999} to $\widetilde k$.
Since
\[
 4\ell\|\widetilde k\|_{L^2(P^2)}
 =4\ell\left\|\frac{k}{16\ell^2\sigma}\right\|_{L^2(P^2)}
 =\frac1{4\ell},
\]
its nondegeneracy condition at level $(4\ell)^{-1}$ holds with probability bounded below by a positive constant depending only on $\ell$ and $|\mu_\ell|/\sigma$.

Applying Lemma~6.1 and (2.13)--(2.14) of \citet{BG1999}, using \eqref{xref:aux:bg-row-moment}, and rescaling the frequency by $16\ell^2$ gives, for $s\ne0$,
\begin{equation}\label{xref:aux:bg-source-cf}
 \left|\E\!\left[\left.
  \exp\!\left\{is\frac{n-1}{2\sigma}A_n\right\}
                      \right|\mathcal F_{-j}\right]\right|
 \le C\bigl\{(|B_j|\,|s|)^{-\ell/2}+|s|^{\ell/2}\bigr\},
\end{equation}
where $C$ depends only on $\ell$, $|\mu_\ell|/\sigma$, and $\sigma^{-3}\E|k(X_1,X_2)|^3$, uniformly over the outside observations.
Enlarging $C$ covers the finitely many small $|B_j|\ge4$ below the threshold of Lemma~6.1, since $(|B_j|\,|s|)^{-\ell/2}+|s|^{\ell/2}\ge 2|B_j|^{-\ell/4}$.

Substitute $s=2\sigma t/(n-1)$ into \eqref{xref:aux:bg-source-cf}.
For $n\ge4(m+1)$, \eqref{eta:blocks} gives $2|B_j|/(n-1)\ge1/(m+1)$ and $2/(n-1)\le4/n$, so
\[
 \begin{aligned}
 |\E(e^{itA_n}\mid\mathcal F_{-j})|
 &\le C\left\{
   \left(\frac{2|B_j|\sigma|t|}{n-1}\right)^{-\ell/2}
    +\left(\frac{2\sigma|t|}{n-1}\right)^{\ell/2}\right\}\\
 &\le C'\left\{(\sigma|t|)^{-\ell/2}
                   +\left(\frac{\sigma|t|}{n}\right)^{\ell/2}\right\},
 \end{aligned}
\]
with $C'$ depending also on $m$.
Combining this estimate with $|\E(e^{itA_n}\mid\mathcal F_{-j})|\le1$ proves \eqref{eta:bg-cf-statement}.
\end{proof}

\subsection{Proof of Lemma~\ref{lem:qbe}}\label{sec:qbe}
\begin{proof}
Fix a real polynomial $p:\R^d\to\R$ of degree at most two.
If $\{p\le0\}$ is empty or all of $\R^d$, the probability difference is zero.
Otherwise $V=\{p=0\}$ is a nonempty proper closed set.
For $\varepsilon>0$,
\begin{equation}\label{eq:qbe-oscillation}
 \sup_{\|y-x\|\le\varepsilon}
 \left|\mathbf1_{\{p(y)\le0\}}-\mathbf1_{\{p(x)\le0\}}\right|
 \le\mathbf1_{\{\operatorname{dist}(x,V)\le\varepsilon\}},
\end{equation}
since if the two indicators differ, continuity of $p$ implies that the segment from $x$ to $y$ meets $V$.
The third-moment case of \citet[Theorem~1]{Sweeting1977}, in the form stated by \citet[preprint version, Section~6.2, Lemma~A2, p.~22]{LSW2012}, therefore gives a constant $C_d>0$, depending only on $d$, such that
\begin{equation}\label{eq:sweeting-input}
 \begin{aligned}
 &|\P\{p(S_M)\le0\}-\P\{p(G)\le0\}|\\
 &\quad\le C_d\E\|Y_1\|^3 M^{-1/2}
 +C_d\P\!\left\{\operatorname{dist}(G,V)
              \le C_d\E\|Y_1\|^3 M^{-1/2}\right\}.
 \end{aligned}
\end{equation}

We now bound the Gaussian probability in \eqref{eq:sweeting-input}.
Write $B_R=\{x\in\R^d:\|x\|\le R\}$ and $T_\varepsilon(E)=\{x\in\R^d:\operatorname{dist}(x,E)\le\varepsilon\}$.
Since $p$ is nonconstant with $\deg p\le2$, the Main Theorem of \citet{Wongkew1993} gives
\begin{equation}\label{eq:wongkew-input}
 \operatorname{Vol}_d\bigl(T_\varepsilon(V\cap B_R)\bigr)
 \le C_d'\sum_{\ell=1}^d\varepsilon^\ell R^{d-\ell},
 \qquad \varepsilon>0,\ R>0,
\end{equation}
with $C_d'$ depending only on $d$ and not on the coefficients of $p$.

For $0<\varepsilon\le1$, partition $\R^d$ into the shells $j\le\|x\|<j+1$ ($j\ge0$).
A point in the $j$th shell within $\varepsilon$ of $V$ lies in $T_\varepsilon(V\cap B_{j+2})$, and the standard normal density on this shell is at most $(2\pi)^{-d/2}e^{-j^2/2}$.
Applying \eqref{eq:wongkew-input} with $R=j+2$ and $\varepsilon^\ell\le\varepsilon$ yields
\begin{equation}\label{eq:gaussian-tube}
 \begin{aligned}
 \P\{\operatorname{dist}(G,V)\le\varepsilon\}
 &\le (2\pi)^{-d/2}C_d'\sum_{j=0}^\infty e^{-j^2/2}
       \sum_{\ell=1}^d\varepsilon^\ell(j+2)^{d-\ell}\\
 &\le C_d''\varepsilon,
 \end{aligned}
\end{equation}
with $C_d''\ge1$ depending only on $d$.
For $\varepsilon>1$, the same bound holds since $C_d''\ge1$ and $\P\{\operatorname{dist}(G,V)\le\varepsilon\}\le1$.
Substituting \eqref{eq:gaussian-tube} into \eqref{eq:sweeting-input} proves \eqref{eq:qbe}.
\end{proof}

\subsection{Concentration of Gaussian quadratic forms}
\label{sec:gaussian-interval-proof}
The next lemma bounds the characteristic function and interval probabilities of a Gaussian quadratic form uniformly over its mean.

\begin{lemma}\label{lem:gaussian-interval}
Fix an integer $r\ge1$ and a constant $c_0>0$. Let $q(y)=y^{\mathsf T}\Lambda y$ on $\R^r$, where $\Lambda=\diag(\mu_1,\ldots,\mu_r)$ with $\mu_1,\ldots,\mu_r\in\R\setminus\{0\}$. There is a constant $C>0$, depending only on $r$, $\Lambda$, and $c_0$, such that for every Gaussian vector $\widetilde G$ in $\R^r$ with $\Cov(\widetilde G)\ge c_0 I_r$,
\begin{equation}\label{xref:upper:gaussian-modulus}
 |\E e^{itq(\widetilde G)}|\le C(1+t^2)^{-r/4},\qquad t\in\R,
\end{equation}
and for every $b\in\R$ and $u\ge0$,
\begin{equation}\label{idp:concentration-menu}
 \P\{|q(\widetilde G)-b|\le u\}\le C
 \begin{cases}
  u^{1/2},&r=1,\\
  \omega(u),&r=2,\\
  u,&r\ge3,
 \end{cases}
\end{equation}
where $\omega(u)=u\log(1+1/u)$ for $u>0$ and $\omega(0)=0$. The function $\omega$ is continuous, increasing, and concave on $[0,\infty)$.
\end{lemma}
\begin{proof}
We first establish the Fourier bound used in \eqref{eta:conditional-fourier}: for every real random variable $Z$ and $u>0$,
\begin{equation}\label{eta:fourier-concentration}
 \sup_{b\in\R}\P\{|Z-b|\le u\}
 \le C_0 u\int_{-1/u}^{1/u}|\E e^{itZ}|\,dt,
\end{equation}
where $C_0=\{2\sin(1/2)\}^{-2}$. To prove \eqref{eta:fourier-concentration}, use
\[
 \left\{\frac{\sin(x/(2u))}{x/(2u)}\right\}^2
 =u\int_{-1/u}^{1/u}(1-u|t|)e^{itx}\,dt.
\]
The left-hand side is nonnegative and at least $\{2\sin(1/2)\}^2$ on $|x|\le u$.
Substituting $x=Z-b$, taking expectations, and applying Fubini's theorem and the triangle inequality yields \eqref{eta:fourier-concentration}.

For the Gaussian quadratic form, put
\[
 a=\E\widetilde G,\qquad
 \Sigma=\Cov(\widetilde G),\qquad
 A=\Sigma^{1/2}\Lambda\Sigma^{1/2}.
\]
The covariance assumption gives
\[
 \|A^{-1}\|\le c_0^{-1}\|\Lambda^{-1}\|,
\]
so every eigenvalue $\tilde\lambda_k$ of $A$ satisfies $|\tilde\lambda_k|\ge c_0/\|\Lambda^{-1}\|$.
Diagonalizing $A=U\diag(\tilde\lambda_1,\ldots,\tilde\lambda_r)U^{\mathsf T}$ with orthogonal $U$ and setting $w=U^{\mathsf T}\Sigma^{-1/2}a$, Gaussian integration yields
\[
 \E e^{itq(\widetilde G)}
 =\exp\{itq(a)\}\prod_{k=1}^r
  (1-2it\tilde\lambda_k)^{-1/2}
  \exp\!\left(-\frac{2t^2\tilde\lambda_k^2 w_k^2}{1-2it\tilde\lambda_k}\right).
\]
Since $\operatorname{Re}\{-(1-2it\tilde\lambda_k)^{-1}\}<0$, the factors containing $w_k$ have modulus at most $1$. Thus
\[
 |\E e^{itq(\widetilde G)}|
 \le\det(I_r+4t^2A^2)^{-1/4}
 \le C(1+t^2)^{-r/4},
\]
uniformly over $a\in\R^r$, which proves \eqref{xref:upper:gaussian-modulus}.

Apply \eqref{eta:fourier-concentration} with $Z=q(\widetilde G)$.
For $0<u\le1$, \eqref{xref:upper:gaussian-modulus} gives
\[
 \begin{aligned}
 \P\{|q(\widetilde G)-b|\le u\}
 &\le Cu\int_{-1/u}^{1/u}(1+t^2)^{-r/4}\,dt\\
 &\le 2Cu\left(1+\int_1^{1/u}t^{-r/2}\,dt\right)
  \le C'\begin{cases}
  u^{1/2},&r=1,\\
  \omega(u),&r=2,\\
  u,&r\ge3.
  \end{cases}
 \end{aligned}
\]
For $u\ge1$, \eqref{idp:concentration-menu} holds after enlarging $C'$ since $u^{1/2},u\ge1$ and $\omega(u)\ge\omega(1)=\log2$; letting $u\downarrow0$ gives $u=0$.
This proves \eqref{idp:concentration-menu}.

Finally, for $u>0$,
\[
 \omega'(u)=\log(1+1/u)-\frac1{u+1}>0,\qquad
 \omega''(u)=-\frac1{u(u+1)^2}<0,
\]
since $\log(1+x)>x/(1+x)$ for $x>0$. Together with $\lim_{u\downarrow0}\omega(u)=0=\omega(0)$, this shows that $\omega$ is continuous, increasing, and concave on $[0,\infty)$.
\end{proof}

\subsection{Proof of Lemma~\ref{lem:diagonal-removal}}
\label{sec:diagonal-removal-proof}
\begin{proof}
Fix $v\in\R^r$ and $b\in\R$, and put $S_{M,v}=M^{-1/2}\sum_{i=1}^M(Y_i-\E Y_1)+v$.
Split the empirical diagonal into two halves:
\begin{equation}\label{diag:blocks}
 \begin{gathered}
 J_1=\{1,\ldots,\lfloor M/2\rfloor\},\qquad
 J_2=\{1,\ldots,M\}\setminus J_1,\\
 D_j=\frac1M\sum_{i\in J_j}\{q(Y_i)-\E q(Y_1)\},
 \qquad j=1,2.
 \end{gathered}
\end{equation}
Then $M^{-1}\sum_{i=1}^M q(Y_i)=\E q(Y_1)+D_1+D_2$.
Since $\E\|Y_1\|^4<\infty$,
\begin{equation}\label{diag:moment}
 \E|D_j|
 \le(\E D_j^2)^{1/2}
 =\frac{\sqrt{|J_j|}}{M}\|q(Y_1)-\E q(Y_1)\|_2
 \le CM^{-1/2}.
\end{equation}

An indicator change in \eqref{eq:diagonal-removal} implies
\[
 \left|q(S_{M,v})-\{b+\E q(Y_1)\}\right|
 \le|D_1+D_2|\le2\max\{|D_1|,|D_2|\}.
\]
Consequently,
\begin{equation}\label{diag:CDF-bands}
 \begin{aligned}
 &\left|\P\left\{q(S_{M,v})-\frac1M\sum_{i=1}^M q(Y_i)\le b\right\}
       -\P\left\{q(S_{M,v})-\E q(Y_1)\le b\right\}\right|\\
 &\quad\le\sum_{j=1}^2
 \P\left\{\left|q(S_{M,v})
               -\{b+\E q(Y_1)\}\right|\le2|D_j|\right\}.
 \end{aligned}
\end{equation}

We estimate each probability by conditioning on $(Y_i)_{i\in J_j}$, which fixes $D_j$ and the sum over $J_j$.
Set $\Sigma=\Cov(Y_1)>0$. The remaining standardized vectors $\Sigma^{-1/2}(Y_i-\E Y_1)$ ($i\in J_{3-j}$) satisfy the assumptions of Lemma~\ref{lem:qbe}.
Using $\P(|Z-t|\le u)=\P(Z\le t+u)+\P(-Z\le u-t)-1$, applying Lemma~\ref{lem:qbe} twice compares the conditional probability with that of a Gaussian vector $\widetilde G$ with mean and covariance
\[
 v+M^{-1/2}\sum_{i\in J_j}(Y_i-\E Y_1),\qquad
 \frac{|J_{3-j}|}{M}\Sigma.
\]
Since $M\ge2$, we have $M/3\le|J_{3-j}|\le 2M/3$, so the error from Lemma~\ref{lem:qbe} is $CM^{-1/2}$ and $\Cov(\widetilde G)\ge\frac13\Sigma\ge\frac13\lambda_{\min}(\Sigma)I_r$.
Lemma~\ref{lem:gaussian-interval} therefore gives
\begin{equation}\label{diag:conditional-band}
 \begin{aligned}
 &\P\left\{\left|q(S_{M,v})
       -\{b+\E q(Y_1)\}\right|\le2|D_j|
                  \,\middle|\,(Y_i)_{i\in J_j}\right\}\\
 &\quad\le CM^{-1/2}+C
 \begin{cases}
 |D_j|^{1/2},&r=1,\\
 \omega(2|D_j|),&r=2,\\
 |D_j|,&r\ge3,
 \end{cases}
 \end{aligned}
\end{equation}
uniformly in $v$, $b$, and $(Y_i)_{i\in J_j}$.

Taking expectations, Jensen's inequality, monotonicity and concavity of $\omega$, and \eqref{diag:moment} yield
\[
 \begin{aligned}
 \E|D_j|^{1/2}
 &\le(\E|D_j|)^{1/2}\le CM^{-1/4},\\
 \E\omega(2|D_j|)
 &\le\omega(2\E|D_j|)\le CM^{-1/2}\log(eM),\\
 \E|D_j|&\le CM^{-1/2}.
 \end{aligned}
\]
Substituting these bounds into \eqref{diag:conditional-band} and then into \eqref{diag:CDF-bands} proves \eqref{eq:diagonal-removal}, uniformly in $v$ and $b$.
\end{proof}

\subsection{Proof of Proposition~\ref{prop:idp-cusp}}
\label{sec:cusp-proof}
\begin{proof}
We construct $g_{b,\epsilon}$ and prove \eqref{cusp:threshold-expansion} and \eqref{cusp:coefficient-bound} in three cases, writing $\varphi_{a,\Sigma}$ for the density of $N_r(a,\Sigma)$ and $p_{a,\Sigma}$ for the density of $q(a+\Sigma^{1/2}G)$.

\smallskip
\noindent\emph{Case 1: $r=2$ and $\Lambda$ is indefinite.}
Throughout this case,
\begin{equation}\label{mix:covcompact}
 c_0I_2\le\Sigma\le C_0I_2,\qquad a\in\R^2.
\end{equation}
Since $\mu_1\mu_2<0$, the fixed invertible matrix
\[
 A_\Lambda=
 \begin{pmatrix}
  \sqrt{|\mu_1|} & -\sqrt{|\mu_2|}\\
  \operatorname{sgn}(\mu_1)\sqrt{|\mu_1|} & \operatorname{sgn}(\mu_1)\sqrt{|\mu_2|}
 \end{pmatrix}
\]
satisfies $q(y)=(A_\Lambda y)_1(A_\Lambda y)_2$ and $|\det A_\Lambda|=2\sqrt{|\det\Lambda|}$.
Let $\tilde\varphi$ be the density of $A_\Lambda(a+\Sigma^{1/2}G)$.
Gaussian differentiation and \eqref{mix:covcompact} give
\[
 \|\tilde\varphi\|_\infty+\|\nabla\tilde\varphi\|_\infty+\|D^2\tilde\varphi\|_\infty\le C,\qquad
 \int_\R\tilde\varphi(x,0)\,dx+\int_\R\tilde\varphi(0,y)\,dy\le C,
\]
uniformly in $a$: translation preserves the derivative norms, and the last integrals are marginal densities at zero.

The change of variables $(x,y)\mapsto(x,xy)$ gives $p_{a,\Sigma}(u)=\int_\R\tilde\varphi(x,u/x)\,dx/|x|$ for $u\ne0$.
Splitting at $|x|=\sqrt{|u|}$ and setting $y=u/x$ in the inner part yields
\begin{align}
 p_{a,\Sigma}(u)
 &=\int_{\sqrt{|u|}}^\infty
       \{\tilde\varphi(x,u/x)+\tilde\varphi(-x,-u/x)\}\,\frac{dx}{x}\notag\\
 &\quad+\int_{\sqrt{|u|}}^\infty
       \{\tilde\varphi(u/y,y)+\tilde\varphi(-u/y,-y)\}\,\frac{dy}{y}.
 \label{mix:productdensity}
\end{align}
For $0<|u|\le1$, replacing the numerators by their values on the axes has error at most
\[
 C|u|\int_{\sqrt{|u|}}^\infty x^{-2}\,dx\le C\sqrt{|u|}.
\]
Also,
\[
 |\tilde\varphi(x,0)+\tilde\varphi(-x,0)+\tilde\varphi(0,x)+\tilde\varphi(0,-x)-4\tilde\varphi(0,0)|
 \le Cx^2\qquad(0\le x\le1).
\]
Integrating over $[\sqrt{|u|},1]$ with measure $dx/x$ and controlling $[1,\infty)$ by the marginal bounds gives
\begin{equation}\label{mix:cusp-density}
 p_{a,\Sigma}(u)=2\tilde\varphi(0,0)\log(1/|u|)+O(1),
 \qquad 0<|u|\le1.
\end{equation}
For $|u|\ge1$, the conditional Gaussian densities are uniformly bounded, so $\tilde\varphi(x,u/x)\le C\int_\R\tilde\varphi(x,z)\,dz$ and similarly in $y$.
Using $x^{-1},y^{-1}\le|u|^{-1/2}$ in \eqref{mix:productdensity} gives
\begin{equation}\label{mix:away-density}
 p_{a,\Sigma}(u)\le C,\qquad |u|\ge1.
\end{equation}

Choose an even smooth $\chi:\R\to[0,1]$ equal to $1$ on $[-1/2,1/2]$ and $0$ outside $[-1,1]$, and put
\begin{equation}\label{mix:Lc}
 L(u)=\int_0^u\chi(z)\log(1/|z|)\,dz,\qquad
 c(a,\Sigma)=2\tilde\varphi(0,0).
\end{equation}
Since $|\det A_\Lambda|=2\sqrt{|\det\Lambda|}$,
\begin{equation}\label{mix:coefficient}
 c(a,\Sigma)
 =\frac{\exp\{-\tfrac12a^{\mathsf T}\Sigma^{-1}a\}}
       {2\pi\sqrt{|\det\Lambda|\det\Sigma}}.
\end{equation}
By \eqref{mix:cusp-density} and \eqref{mix:away-density}, $p_{a,\Sigma}-c(a,\Sigma)L'$ is uniformly bounded on $\R\setminus\{0\}$, and hence
\begin{equation}\label{mix:cusp-decomposition}
 \left|F_{a,\Sigma}(b+d)-F_{a,\Sigma}(b)
      -c(a,\Sigma)\{L(b+d)-L(b)\}\right|\le C|d|.
\end{equation}
Differentiating \eqref{mix:coefficient} gives, for symmetric $S\in\R^{2\times2}$,
\[
 \begin{aligned}
 \nabla_a c(a,\Sigma)&=-c(a,\Sigma)\Sigma^{-1}a,\\
 D_\Sigma c(a,\Sigma)[S]
 &=\tfrac12c(a,\Sigma)
   \{a^{\mathsf T}\Sigma^{-1}S\Sigma^{-1}a-\tr(\Sigma^{-1}S)\}.
 \end{aligned}
\]
Both derivatives are uniformly bounded on the convex domain \eqref{mix:covcompact}, so integration along line segments gives
\begin{equation}\label{mix:coefficient-Lipschitz}
 |c(a,\Sigma)|\le C,\qquad
 |c(a,\Sigma)-c(a',\Sigma')|
 \le C(\|a-a'\|+\|\Sigma-\Sigma'\|).
\end{equation}

To construct $g_{b,\epsilon}$, regularize $L$ for $0<\epsilon\le1/4$ by
\begin{equation}\label{mix:regularization}
 L_\epsilon(u)=\int_0^u\chi(z)\log(z^2+\epsilon^2)^{-1/2}\,dz.
\end{equation}
Setting $z=\epsilon w$ and differentiating directly give
\begin{align}
 \|L-L_\epsilon\|_\infty
 &\le\frac12\int_{-1}^1\log(1+\epsilon^2/z^2)\,dz
 \le C\epsilon,\label{xref:aux:regularization-integral}\\
 \|L_\epsilon'\|_\infty&\le C\log(e/\epsilon),
 \label{mix:regularization-bounds}
\end{align}
where the first bound uses $\log(1+w^{-2})\in L^1(\R)$.
Differentiating once more,
\[
 L_\epsilon''(z)=\chi'(z)\log(z^2+\epsilon^2)^{-1/2}-\chi(z)\frac{z}{z^2+\epsilon^2}.
\]
The first term is uniformly bounded and supported on $1/2\le|z|\le1$, so its integral over any interval of length $h>0$ is at most $C\min(h,1)\le C\log(1+h/\epsilon)$.
For the second term,
\[
 \int_u^{u+h}\frac{|z|}{z^2+\epsilon^2}\,dz
 \le\int_{-h/2}^{h/2}\frac{dz}{\sqrt{z^2+\epsilon^2}}
 =2\operatorname{arsinh}\frac{h}{2\epsilon}
 \le C\log(1+h/\epsilon).
\]
Hence
\begin{equation}\label{xref:aux:regularized-derivative-increment}
 |L_\epsilon'(b+d)-L_\epsilon'(b)|
 \le C\log(1+|d|/\epsilon)\le C\sqrt{|d|/\epsilon},
\end{equation}
and integration from $b$ to $b+d$ yields
\begin{equation}\label{mix:regularization-remainder}
 |L_\epsilon(b+d)-L_\epsilon(b)-dL_\epsilon'(b)|
 \le C\epsilon^{-1/2}|d|^{3/2}.
\end{equation}

Set $g_{b,\epsilon}(a,\Sigma)=c(a,\Sigma)L_\epsilon'(b)$.
Boundedness and \eqref{cusp:coefficient-bound} follow from \eqref{mix:coefficient-Lipschitz} and \eqref{mix:regularization-bounds}.
Substituting into \eqref{mix:cusp-decomposition} and using $|d|\le\epsilon+\epsilon^{-1/2}|d|^{3/2}$,
\[
 \begin{aligned}
 &|F_{a,\Sigma}(b+d)-F_{a,\Sigma}(b)-d\,g_{b,\epsilon}(a,\Sigma)|\\
 &\quad\le C|d|+2|c(a,\Sigma)|\|L-L_\epsilon\|_\infty
        +|c(a,\Sigma)|\,|L_\epsilon(b+d)-L_\epsilon(b)-dL_\epsilon'(b)|\\
 &\quad\le C\{\epsilon+\epsilon^{-1/2}|d|^{3/2}\},
 \end{aligned}
\]
which proves \eqref{cusp:threshold-expansion} for indefinite $\Lambda$.

\smallskip
\noindent\emph{Case 2: $r=2$ and $\Lambda$ is definite.}
Suppose first that $\Lambda>0$.
The change of variables $\Lambda^{1/2}x=\sqrt t(\cos\theta,\sin\theta)^{\mathsf T}$ gives, for $t>0$,
\[
 p_{a,\Sigma}(t)=\frac1{2\sqrt{\det\Lambda}}
 \int_0^{2\pi}
 \varphi_{a,\Sigma}\bigl(
 \sqrt t\,\Lambda^{-1/2}(\cos\theta,\sin\theta)^{\mathsf T}
 \bigr)\,d\theta\le C,
\]
uniformly in $a$ since $\|\varphi_{a,\Sigma}\|_\infty\le(2\pi c_0)^{-1}$.
For negative definite $\Lambda$, apply this argument to $-q$.
Taking $g_{b,\epsilon}=0$, \eqref{cusp:coefficient-bound} holds trivially, and
\[
 |F_{a,\Sigma}(b+d)-F_{a,\Sigma}(b)|
 \le C|d|\le C\{\epsilon+\epsilon^{-1/2}|d|^{3/2}\},
\]
proving \eqref{cusp:threshold-expansion} for definite $\Lambda$.

\smallskip
\noindent\emph{Case 3: $r\ge3$.}
By \eqref{xref:upper:gaussian-modulus} in Lemma~\ref{lem:gaussian-interval},
\[
 |\E e^{itq(a+\Sigma^{1/2}G)}|
 \le C(1+t^2)^{-r/4}\le C(1+|t|)^{-3/2}.
\]
Fourier inversion yields a bounded continuous density $p_{a,\Sigma}$ satisfying
\begin{equation}\label{high:density-bounds}
 \|p_{a,\Sigma}\|_\infty\le C,\qquad
 |p_{a,\Sigma}(b+d)-p_{a,\Sigma}(b)|\le C|d|^{1/2}.
\end{equation}
The first bound follows by integrating the characteristic function; for the second,
\[
 |p_{a,\Sigma}(b+d)-p_{a,\Sigma}(b)|
 \le C\int_\R\min\{2,|td|\}(1+|t|)^{-3/2}\,dt
 \le C|d|^{1/2},
\]
splitting at $|t|=|d|^{-1}$ when $0<|d|\le1$ and using $\|p_{a,\Sigma}\|_\infty\le C$ when $|d|>1$.

To prove \eqref{cusp:coefficient-bound}, we next show
\begin{equation}\label{high:parameter-lipschitz}
 \sup_{b\in\R}|p_{a,\Sigma}(b)-p_{a',\Sigma'}(b)|
 \le C(\|a-a'\|+\|\Sigma-\Sigma'\|).
\end{equation}
For $z\in\R^r$ and symmetric $S\in\R^{r\times r}$,
\[
 \begin{aligned}
 D_a\varphi_{a,\Sigma}(x)[z]
 &=z^{\mathsf T}\Sigma^{-1}(x-a)\varphi_{a,\Sigma}(x),\\
 D_\Sigma\varphi_{a,\Sigma}(x)[S]
 &=\tfrac12\bigl\{
 (x-a)^{\mathsf T}\Sigma^{-1}S\Sigma^{-1}(x-a)
                -\tr(\Sigma^{-1}S)\bigr\}\varphi_{a,\Sigma}(x).
 \end{aligned}
\]
Using $(1+u^2)e^{-u^2/2}\le Ce^{-u^2/4}$ with $u=\|\Sigma^{-1/2}(x-a)\|$,
\begin{equation}\label{high:gaussian-density-envelope}
 |D_a\varphi_{a,\Sigma}(x)[z]|+|D_\Sigma\varphi_{a,\Sigma}(x)[S]|
 \le C(\|z\|+\|S\|)\varphi_{a,2\Sigma}(x).
\end{equation}
Join the parameters by $a_s=(1-s)a+sa'$ and $\Sigma_s=(1-s)\Sigma+s\Sigma'$ ($0\le s\le1$), so $c_0I_r\le\Sigma_s\le C_0I_r$.
By \eqref{high:gaussian-density-envelope} and Fubini's theorem, for every bounded interval $I$,
\[
 \begin{aligned}
 \left|\int_I\{p_{a',\Sigma'}(y)-p_{a,\Sigma}(y)\}\,dy\right|
 &=\left|\int_0^1\int_{\{x:q(x)\in I\}}\partial_s\varphi_{a_s,\Sigma_s}(x)\,dx\,ds\right|\\
 &\le C(\|a'-a\|+\|\Sigma'-\Sigma\|)
 \int_0^1\P\{q(a_s+(2\Sigma_s)^{1/2}G)\in I\}\,ds\\
 &\le C(\|a'-a\|+\|\Sigma'-\Sigma\|)|I|,
 \end{aligned}
\]
where the last line uses \eqref{high:density-bounds} on $2c_0I_r\le 2\Sigma_s\le 2C_0I_r$.
Taking $I=[b,b+t]$, dividing by $t>0$, and letting $t\downarrow0$ proves \eqref{high:parameter-lipschitz} by continuity of the densities.

Finally,
\begin{equation}\label{high:threshold-expansion}
 \begin{aligned}
 |F_{a,\Sigma}(b+d)-F_{a,\Sigma}(b)-d\,p_{a,\Sigma}(b)|
 &=\left|\int_0^d\{p_{a,\Sigma}(b+t)-p_{a,\Sigma}(b)\}\,dt\right|\\
 &\le C\int_0^{|d|}t^{1/2}\,dt\le C|d|^{3/2}.
 \end{aligned}
\end{equation}
Taking $g_{b,\epsilon}(a,\Sigma)=p_{a,\Sigma}(b)$, \eqref{high:density-bounds} and \eqref{high:parameter-lipschitz} give boundedness and \eqref{cusp:coefficient-bound}, while \eqref{high:threshold-expansion} gives \eqref{cusp:threshold-expansion}.
\end{proof}

\Needspace{8\baselineskip}
\section{\texorpdfstring{Auxiliary estimates for Theorem~\ref{thm:sharpness}}{Auxiliary estimates for Theorem 2.2}}
\label{sec:sharpness-proof}

\subsection{Proof of Lemma~\ref{lem:lower-gaussian-decomposition}}
\label{sec:lower-gaussian-decomposition}
\begin{proof}
We first derive \eqref{lower:sampleidentity}.
For real $x_1,\ldots,x_{n_j}$ with $\bar x=n_j^{-1}\sum_{i=1}^{n_j}x_i$,
\begin{equation}\label{xref:lower12:scalar-identity}
 \frac2{n_j-1}\sum_{1\le i<\ell\le n_j}x_ix_\ell
 =\frac1{n_j}\Bigl(\sum_{i=1}^{n_j} x_i\Bigr)^2
 -\frac1{n_j-1}\sum_{i=1}^{n_j}(x_i-\bar x)^2.
\end{equation}
Apply \eqref{xref:lower12:scalar-identity} to each coordinate in \eqref{lower:finite-representation}.
Using $\frac1{n_j-1}\sum_i\xi_i^2=\nu+D_{\xi,j}+\frac1{n_j(n_j-1)}\sum_i\xi_i^2$ and expanding the first-coordinate squares gives \eqref{lower:sampleidentity}, where
\begin{equation}\label{lower:sampleerror}
 \begin{aligned}
 \mathcal R_{n_j}
 &=\frac{\mu_1}{(1+\nu)(n_j-1)}
 \Biggl\{S_{\xi,j}^2-\frac1{n_j}\sum_{i=1}^{n_j}\xi_i^2
 -2\sum_{i=1}^{n_j}\xi_i\left(G_{1i}-\frac{G_{10,j}}{\sqrt{n_j}}\right)\\
 &\qquad\qquad
 -\left[\sum_{i=1}^{n_j}\left(G_{1i}-\frac{G_{10,j}}{\sqrt{n_j}}\right)^2
                                      -(n_j-1)\right]\Biggr\}\\
 &\quad-\frac1{n_j-1}\sum_{a=2}^r\mu_a
 \left[\sum_{i=1}^{n_j}\left(G_{ai}-\frac{G_{a0,j}}{\sqrt{n_j}}\right)^2
                                      -(n_j-1)\right].
 \end{aligned}
\end{equation}
The Gaussian sample means are i.i.d.\ standard normal and independent of their centered observations:
\[
 (G_{10,j},\ldots,G_{r0,j})\perp
 \left((\xi_i)_i,\;(G_{ai}-G_{a0,j}/\sqrt{n_j})_{a,i}\right).
\]
Thus they are independent of $(\xi_1,\ldots,\xi_{n_j},\mathcal R_{n_j})$.

We next bound the remainder in \eqref{lower:sampleerror}.
Since the $\xi_i$ are centered with variance $\nu$,
\[
 \E S_{\xi,j}^2=\frac1{n_j}\sum_{i=1}^{n_j}\E\xi_i^2=\nu.
\]
For the first term in braces, $S_{\xi,j}^2-n_j^{-1}\sum_i\xi_i^2=\frac2{n_j}\sum_{i<\ell}\xi_i\xi_\ell$.
Distinct scalar pairs are orthogonal, so
\[
 \E\left(S_{\xi,j}^2-\frac1{n_j}\sum_{i=1}^{n_j}\xi_i^2\right)^2
 =\frac4{n_j^2}\binom{n_j}{2}\nu^2
 =\frac{2(n_j-1)\nu^2}{n_j}.
\]
Using $\sum_i\xi_i(G_{1i}-G_{10,j}/\sqrt{n_j})=\sum_i(\xi_i-S_{\xi,j}/\sqrt{n_j})G_{1i}$ and $\sum_i(G_{ai}-G_{a0,j}/\sqrt{n_j})^2\sim\chi^2_{n_j-1}$,
\[
 \begin{aligned}
 \E\left\{\sum_{i=1}^{n_j}\xi_i
        \left(G_{1i}-\frac{G_{10,j}}{\sqrt{n_j}}\right)\right\}^2
 &=\E\left(\sum_{i=1}^{n_j}\xi_i^2-S_{\xi,j}^2\right)=\nu(n_j-1),\\
 \E\left\{\sum_{i=1}^{n_j}
       \left(G_{ai}-\frac{G_{a0,j}}{\sqrt{n_j}}\right)^2-(n_j-1)\right\}^2
 &=2(n_j-1).
 \end{aligned}
\]

The linear Gaussian term has conditional mean zero given $(\xi_1,\ldots,\xi_{n_j})$, and its covariance with each centered Gaussian square sum is zero by sign symmetry of $(G_{1i})$.
The scalar pair sum is independent of the Gaussian square sums, and distinct Gaussian coordinates are independent.
Using these orthogonalities in \eqref{lower:sampleerror} gives
\begin{equation}\label{lower:sampleerror-second-moment}
 \E\mathcal R_{n_j}^2
 =\frac{\mu_1^2}{(1+\nu)^2(n_j-1)}
       \left(4\nu+2+\frac{2\nu^2}{n_j}\right)
   +\frac2{n_j-1}\sum_{a=2}^r\mu_a^2.
\end{equation}
Since $4\nu+2+2\nu^2/n_j\le2(1+\nu)^2$ and $n_j\ge2$, this is at most $4n_j^{-1}\sum_{a=1}^r\mu_a^2$.
Therefore
\[
 \E|\mathcal R_{n_j}|\le\|\mathcal R_{n_j}\|_2\le Cn_j^{-1/2},
\]
which proves \eqref{lower:errorLone}.
\end{proof}

\subsection{Proof of Lemma~\ref{lem:lower-poisson-comparison}}
\label{sec:lower-poisson-comparison-proof}
\begin{proof}
We estimate the changes from \eqref{lower:mixed-exact} to the Poisson model \eqref{lower:poisson-model} for large $j$ with $n_j\ge3$ and $t\le1$.
Applying Lemma~\ref{lem:gaussian-interval} with $r=2$ and $\Lambda=\diag(1,-\eta)$ gives
\begin{equation}\label{lower:concentration}
 \sup_{z,x\in\R}\P\left\{
 x<\frac{(z+G_{10,j})^2}{1+\nu}-\eta G_{20,j}^2\le x+u\right\}
 \le C\omega(u),\qquad u\ge0.
\end{equation}
Because $\omega$ is increasing and concave on $[0,\infty)$ with $\omega(0)=0$, it is subadditive and satisfies $\omega(\lambda u)\le\max\{1,\lambda\}\omega(u)$ for $\lambda>0$.

By Lemma~\ref{lem:lower-gaussian-decomposition}, $(G_{10,j},G_{20,j})$ is independent of $(\xi_1,\ldots,\xi_{n_j},\mathcal R_{n_j})$.
Conditioning on these variables and applying \eqref{lower:concentration}, Jensen's inequality, and \eqref{lower:errorLone} yields
\[
 |\P(A_{n_j}\le\eta-1)-\P(A_{n_j}-\mathcal R_{n_j}\le\eta-1)|
 \le C\E\omega(|\mathcal R_{n_j}|)
 \le C\omega(\E|\mathcal R_{n_j}|)
 \le Cn_j^{-1/2}\log n_j.
\]

Next replace every value $|\xi_i|>b_j$ by zero, setting $\widetilde\xi_i=\xi_i\mathbf1_{\{|\xi_i|\le b_j\}}$ and $\widetilde D_{\xi,j}=n_j^{-1}\sum_i\widetilde\xi_i^2-\nu$.
This changes the statistic with probability at most $n_jq_{>j}$.
Let $N_j\sim\operatorname{Binomial}(n_j,1/(4n_j))$ count the values $\pm b_j$ in this modified sample.
Conditional on their positions and signs, relabeling the remaining $n_j-N_j$ indices as $1,\ldots,n_j-N_j$, those values are i.i.d.\ copies of a centered variable $\zeta$ with law $\mathcal L(\widetilde\xi_1\mid|\widetilde\xi_1|<b_j)$.
Since $1-1/(4n_j)\ge1/2$,
\[
 v:=\E\zeta^2=\frac{\nu_{<j}}{1-1/(4n_j)},\qquad
 \E|\zeta|^3\le2\E|\xi_1|^3,\qquad
 \E\zeta^4\le2\left(1+\sum_{i<j}p_i b_i^4\right).
\]
This law includes the zero mass from the replaced observations.
Using $(1-1/(4n_j))v=\nu_{<j}$, $b_j^2/n_j=(1+\nu)t$, and $\nu=\nu_{<j}+(1+\nu)t/4+\nu_{>j}$,
\begin{equation}\label{lower:diagonal-decomposition}
 \widetilde D_{\xi,j}
 =(1+\nu)t(N_j-\tfrac14)
   -\frac{v(N_j-\tfrac14)}{n_j}-\nu_{>j}
   +\frac1{n_j}\sum_{i=1}^{n_j-N_j}(\zeta_i^2-v).
\end{equation}
The last sum is centered conditional on $N_j$, and
\[
 \E\left|\frac1{n_j}\sum_{i=1}^{n_j-N_j}(\zeta_i^2-v)\right|
 \le\sqrt{\frac{2(1+\sum_{i<j}p_i b_i^4)}{n_j}},\qquad
 \E|N_j-\tfrac14|\le\frac12.
\]
Hence
\[
 \E\bigl|\widetilde D_{\xi,j}-(1+\nu)t(N_j-\tfrac14)\bigr|
 \le C\left\{
 \sqrt{\frac{1+\sum_{i<j}p_i b_i^4}{n_j}}
                     +n_j^{-1}+\nu_{>j}\right\}.
\]
Applying \eqref{lower:concentration} conditionally and Jensen's inequality, we may replace $\widetilde D_{\xi,j}$ by $(1+\nu)t(N_j-1/4)$ at CDF cost at most
\begin{equation}\label{lower:freeze-diagonal}
 C\omega\!\left(
 \sqrt{\frac{1+\sum_{i<j}p_i b_i^4}{n_j}}
                     +n_j^{-1}+\nu_{>j}\right).
\end{equation}

We next replace $n_j^{-1/2}\sum_{i=1}^{n_j-N_j}\zeta_i$ by a Gaussian sum of matching variance.
Conditional on $N_j$ and the independent signs $(\epsilon_\ell)_{\ell=1}^{N_j}$, define
\[
 \Psi(z)=\P\left\{
 \frac{\bigl(z+\sqrt{(1+\nu)t}
                   \sum_{\ell=1}^{N_j}\epsilon_\ell+G_{10,j}\bigr)^2}{1+\nu}
              -\eta G_{20,j}^2\le t(N_j-\tfrac14)\right\}.
\]
Because $\Psi$ is the convolution of a $[0,1]$-valued function with the standard normal density $\varphi$,
\[
 \|\Psi^{(k)}\|_\infty\le\|\varphi^{(k)}\|_1,
 \qquad k=1,2,3,
\]
uniformly in $N_j$ and the signs.
Replacing each $\zeta_i/\sqrt{n_j}$ one at a time by an independent $N(0,v/n_j)$ variable via Lindeberg replacement \citep{Chatterjee2006}, the matching first two moments cancel the first two Taylor terms, leaving per-step error at most
\begin{equation}\label{xref:lower12:old-row-remainder}
 \frac{\|\varphi^{(3)}\|_1}{6n_j^{3/2}}
       \{\E|\zeta|^3+v^{3/2}\E|Z_1|^3\}.
\end{equation}
Summing over $n_j-N_j\le n_j$ steps gives total error $O(n_j^{-1/2})$.

The first Gaussian coordinate now has mean $\sqrt t\sum_{\ell=1}^{N_j}\epsilon_\ell$ and variance
\begin{equation}\label{lower:variance-compensation}
 \sigma_1^2:=\frac{1+(1-N_j/n_j)v}{1+\nu}
 =1-\frac t4-\frac{\nu_{>j}}{1+\nu}
             -\frac{v(N_j-\tfrac14)}{n_j(1+\nu)}.
\end{equation}
For $\tau>0$, the $N(0,\tau)$ density $\varphi_\tau$ satisfies $\partial_\tau\varphi_\tau(z)=\frac{z^2-\tau}{2\tau^2}\varphi_\tau(z)$ and hence $\|\partial_\tau\varphi_\tau\|_1\le\tau^{-1}$. Integration in $\tau$ gives
\begin{equation}\label{delta:normal-variance-density}
 \|\varphi_{\tau_1}-\varphi_{\tau_2}\|_1\le\left|\log\frac{\tau_1}{\tau_2}\right|,
 \qquad \tau_1,\tau_2>0.
\end{equation}
Since $\sigma_1^2\ge(1+\nu)^{-1}>1/2$ and $1-t/4\ge3/4>1/2$, applying \eqref{delta:normal-variance-density} conditionally on $N_j$, $(\epsilon_\ell)$, and $G_{20,j}$ shows that replacing $\sigma_1^2$ by $1-t/4$ incurs CDF cost at most $2\E|\sigma_1^2-(1-t/4)|\le C(\nu_{>j}+n_j^{-1})$.

Finally, by \citet[Proposition~1]{LeCam1960}, couple $N_j$ with $N_{\mathrm P}\sim\operatorname{Poisson}(1/4)$, using the same independent signs, at error at most $n_j(4n_j)^{-2}=1/(16n_j)$.
The resulting variable has the law of $T_t^*$ in \eqref{lower:poisson-model}.
Adding the preceding errors yields
\begin{equation}\label{lower:poisson-comparison-bound}
 \begin{aligned}
 &|\P(A_{n_j}\le\eta-1)-\P(T_t^*\le0)|\\
 &\quad\le C\Biggl\{
 n_j^{-1/2}\log n_j+n_jq_{>j}\\
 &\qquad\qquad+\omega\!\left(
 \sqrt{\frac{1+\sum_{i<j}p_i b_i^4}{n_j}}
                    +n_j^{-1}+\nu_{>j}\right)
                    +\nu_{>j}+n_j^{-1}\Biggr\}.
 \end{aligned}
\end{equation}

By \eqref{lower:common-moment-errors}, \eqref{lower:law-tails}, and \eqref{lower:t-def},
\[
 \sqrt{\frac{1+\sum_{i<j}p_i b_i^4}{n_j}}\log n_j
 \le C2^{-j}t,\qquad
 n_jq_{>j}+\nu_{>j}\le Ct^2.
\]
Since $1+\sum_{i<j}p_i b_i^4\ge1$ and $\omega$ is subadditive,
\[
 \begin{aligned}
 &n_j^{-1/2}\log n_j+n_j^{-1}
 +\omega\!\left(
 \sqrt{\frac{1+\sum_{i<j}p_i b_i^4}{n_j}}
                       +n_j^{-1}+\nu_{>j}\right)\\
 &\quad\le C\sqrt{\frac{1+\sum_{i<j}p_i b_i^4}{n_j}}\log n_j
       +C\omega(\nu_{>j})\\
 &\quad\le C\{2^{-j}t+t^2\log(e/t)\}.
 \end{aligned}
\]
Substituting these bounds into \eqref{lower:poisson-comparison-bound} proves \eqref{lower:poisson-comparison}.
\end{proof}

\subsection{Proof of Lemma~\ref{lem:lower-gaussian-cusp}}
\label{sec:lower-gaussian-cusp-proof}
\begin{proof}
To prove \eqref{lower:cusp-expansion}, we compute the density of $(\sqrt a\,Z_1+b)^2-\eta Z_2^2$ near zero for $a\in[1/2,3/2]$, $|b|\le1$, and $0<|u|\le1/2$.
The two factors
\[
 \sqrt a\,Z_1+b-\sqrt\eta\,Z_2,
 \qquad \sqrt a\,Z_1+b+\sqrt\eta\,Z_2
\]
have joint density
\[
 f(x,y)=\frac1{4\pi\sqrt{a\eta}}
 \exp\!\left\{-\frac{(x+y-2b)^2}{8a}
                    -\frac{(y-x)^2}{8\eta}\right\}.
\]
Their product has density $p(u)=\int_\R f(x,u/x)\,dx/|x|$ for $u\ne0$.
Splitting at $|x|=\sqrt{|u|}$ and setting $y=u/x$ in the inner part gives, for both signs of $u$,
\begin{align}
 p(u)
 &=\int_{\sqrt{|u|}}^\infty
       \{f(x,u/x)+f(-x,-u/x)\}\,\frac{dx}{x}\notag\\
 &\quad+\int_{\sqrt{|u|}}^\infty
       \{f(u/y,y)+f(-u/y,-y)\}\,\frac{dy}{y}.
 \label{lower:productdensity}
\end{align}

The density $f$ and its derivatives satisfy uniform Gaussian bounds on $a\in[1/2,3/2]$, $|b|\le1$.
Hence
\[
 \begin{aligned}
 &\left|p(u)-\int_{\sqrt{|u|}}^\infty
 \frac{f(x,0)+f(-x,0)+f(0,x)+f(0,-x)}{x}\,dx\right|\\
 &\quad\le C|u|\int_{\sqrt{|u|}}^\infty x^{-2}e^{-cx^2}\,dx
 \le C\sqrt{|u|}.
 \end{aligned}
\]
Near zero the numerator is even in $x$, so it equals $4f(0,0)+O(x^2)$.
Thus
\begin{equation}\label{xref:lower12:product-density-asymptotic}
 p(u)=2f(0,0)\log(1/|u|)+d_0(a,b)+O(\sqrt{|u|}),
\end{equation}
where
\begin{equation}\label{lower:d0-def}
 \begin{aligned}
 d_0(a,b)
 &=\int_0^1
 \frac{f(x,0)+f(-x,0)+f(0,x)+f(0,-x)-4f(0,0)}{x}\,dx\\
 &\quad+\int_1^\infty
 \frac{f(x,0)+f(-x,0)+f(0,x)+f(0,-x)}{x}\,dx.
 \end{aligned}
\end{equation}
The same $d_0$ applies on both sides of zero.
Parameter derivatives of the first numerator remain even in $x$ and are $O(x^2)$ at zero, while the second integrand has Gaussian decay; hence $d_0$ is smooth in $(a,b)$.
Replacing $b$ by $-b$ reflects both coordinates, so $d_0$ is even in $b$.
Since $2f(0,0)=(2\pi\sqrt{a\eta})^{-1}e^{-b^2/(2a)}$ is also smooth and even in $b$, Taylor's theorem at $(1,0)$ yields
\begin{equation}\label{lower:cusp-coefficients}
 \left|2f(0,0)-\frac1{2\pi\sqrt\eta}\right|
 +|d_0(a,b)-d_0(1,0)|\le C(|a-1|+b^2).
\end{equation}

Take $d=(2\pi\sqrt\eta)^{-1}+d_0(1,0)$.
Using $\int_0^u\log(1/|v|)\,dv=u\log(1/|u|)+u$ in \eqref{xref:lower12:product-density-asymptotic} together with \eqref{lower:cusp-coefficients}, we obtain
\[
 \begin{aligned}
 F_{a,b}(u)-F_{a,b}(0)
 &=2f(0,0)u\log(1/|u|)+\{2f(0,0)+d_0(a,b)\}u+O(|u|^{3/2})\\
 &=\frac{u\log(1/|u|)}{2\pi\sqrt\eta}+du
   +O\!\left((|a-1|+b^2)|u|\log\frac e{|u|}+|u|^{3/2}\right),
 \end{aligned}
\]
which proves \eqref{lower:cusp-expansion}.

For \eqref{lower:heat}, write $\varphi_a(z)=(2\pi a)^{-1/2}e^{-z^2/(2a)}$ and
\[
 F_{a,b}(0)=\int_\R\P(\eta Z_2^2\ge v^2)\varphi_a(v-b)\,dv.
\]
The probability in the integrand is bounded and even in $v$, and the derivatives of $\varphi_a(v-b)$ are uniformly integrable on compact parameter sets.
Differentiating under the integral sign gives smoothness, evenness in $b$, and
\[
 \partial_aF_{a,b}(0)=\tfrac12\partial_b^2F_{a,b}(0),
\]
since $\partial_a\varphi_a(v-b)=\tfrac12\partial_b^2\varphi_a(v-b)$.
\end{proof}

\subsection{Proof of Lemma~\ref{lem:lower-smooth-comparison}}
\label{sec:lower-smooth-proof}
\begin{proof}
We use Lindeberg replacement \citep{Chatterjee2006}, replacing $Y_1,\ldots,Y_n$ one at a time by independent $N_r(0,\Sigma)$ vectors $G_1,\ldots,G_n$.
At stage $i$, write the independent observations as $V_1,\ldots,V_n$, where $V_j=G_j$ for $j<i$, $V_j=Y_j$ for $j>i$, and we compare $V_i=Y_i$ with $V_i=G_i$.
Conditional on $(V_j)_{j\ne i}$,
\begin{equation}\label{xref:lower3:replacement-linear}
 \begin{aligned}
 \frac2{n-1}\sum_{1\le j<\ell\le n}V_j^{\mathsf T}\Lambda V_\ell
 &=\frac2{n-1}\sum_{\substack{1\le j<\ell\le n\\j,\ell\ne i}}
                        V_j^{\mathsf T}\Lambda V_\ell+L_i,\\
 L_i&=\frac2{n-1}V_i^{\mathsf T}\Lambda\sum_{j\ne i}V_j.
 \end{aligned}
\end{equation}
For either law of $V_i$, the mean is zero, the covariance is $\Sigma$, and the third mixed moments vanish by symmetry.
Thus the Taylor terms through degree three agree, and each fourth-order remainder is bounded by $\|f^{(4)}\|_\infty|L_i|^4/24$.

To bound $\E|L_i|^4$, condition on $V_i=y$ and put $w_j=y^{\mathsf T}\Lambda V_j$ for $j\ne i$.
Since $\|\Sigma\|\le K$, these scalars are independent and centered with
\[
 \E w_j^2\le C\|y\|^2,\qquad
 \E w_j^4\le C(1+\E\|Y\|^4)\|y\|^4.
\]
Expanding the fourth power gives
\begin{equation}\label{xref:lower3:fourth-sum}
 \begin{aligned}
 \E\left(\sum_{j\ne i}w_j\right)^4
 &=\sum_{j\ne i}\E w_j^4
   +6\sum_{\substack{1\le j<\ell\le n\\j,\ell\ne i}}
                      \E w_j^2\,\E w_\ell^2\\
 &\le C\{n(1+\E\|Y\|^4)+n^2\}\|y\|^4.
 \end{aligned}
\end{equation}
For either law of $V_i$, $\E\|V_i\|^4\le C(1+\E\|Y\|^4)$.
Integrating \eqref{xref:lower3:fourth-sum} and using \eqref{xref:lower3:replacement-linear} yields $\E|L_i|^4\le C(1+\E\|Y\|^4)^2/n^2$.
Summing over $i=1,\ldots,n$ gives
\begin{equation}\label{xref:lower3:lindeberg-bound}
 \left|\E f\!\left(\frac2{n-1}\sum_{1\le i<\ell\le n}Y_i^{\mathsf T}\Lambda Y_\ell\right)
       -\E f\!\left(\frac2{n-1}\sum_{1\le i<\ell\le n}G_i^{\mathsf T}\Lambda G_\ell\right)\right|
 \le\frac{C(1+\E\|Y\|^4)^2}{n}\|f^{(4)}\|_\infty.
\end{equation}

For the all-Gaussian sample, an orthogonal transformation of the indices with first row $n^{-1/2}(1,\ldots,1)$ gives independent $\Gamma_0,\ldots,\Gamma_{n-1}\sim N_r(0,\Sigma)$ with $\Gamma_0\overset d=G_\Sigma$ and
\begin{equation}\label{xref:lower3:gaussian-sample}
 \frac2{n-1}\sum_{1\le i<\ell\le n}G_i^{\mathsf T}\Lambda G_\ell
 =\Gamma_0^{\mathsf T}\Lambda\Gamma_0-\tr(\Lambda\Sigma)
  -\frac1{n-1}\sum_{\ell=1}^{n-1}
       \bigl\{\Gamma_\ell^{\mathsf T}\Lambda\Gamma_\ell-\tr(\Lambda\Sigma)\bigr\}.
\end{equation}
The last average is independent of $\Gamma_0$, centered, and has variance
\[
 \frac{2\tr(\Lambda\Sigma\Lambda\Sigma)}{n-1}\le\frac{C}{n}.
\]
Taylor expansion in this average cancels the linear term and leaves error at most $Cn^{-1}\|f''\|_\infty$.
Adding this bound to \eqref{xref:lower3:lindeberg-bound} and using $1\le(1+\E\|Y\|^4)^2$ proves \eqref{lower:smoothbound}.
\end{proof}

\hypersetup{urlcolor=blue}\setlength{\bibsep}{3pt plus 0.5pt minus 0.5pt}

\end{document}